\documentclass[11pt,a4paper]{article}
\usepackage[margin=25mm]{geometry}
\usepackage[T1]{fontenc}
\usepackage{lmodern,amsmath,amssymb,amsthm,mathtools,microtype}
\usepackage{enumitem,float,xcolor,graphicx}
\usepackage{tikz}
\usepackage[hidelinks]{hyperref}

\newtheorem{theorem}{Theorem}[section]
\newtheorem{lemma}[theorem]{Lemma}
\newtheorem{proposition}[theorem]{Proposition}
\newtheorem{corollary}[theorem]{Corollary}
\newtheorem{obser}[theorem]{Observation}
\newtheorem{claim}[theorem]{Claim}
\newtheorem{constructure}[theorem]{Construction}
\theoremstyle{definition}
\newtheorem{question}[theorem]{Question}

\theoremstyle{remark}
\newtheorem{remark}[theorem]{Remark}

\newcommand{\F}{\mathcal F}

\newcommand{\G}{\mathcal G}

\newcommand{\Ds}{\mathcal D}
\newcommand{\Nbh}{\mathcal N}
\newcommand{\m}{\mathcal}

\allowdisplaybreaks[1]
\hypersetup{
  pdftitle={Star-complemented families: From local covers to unions of stars},
  pdfauthor={Yang Huang},
  pdfsubject={Extremal set theory and uniform hypergraphs}
}

\begin{document}

\title{Star-complemented families: From local covers to unions of stars}
\author{Yang Huang\thanks{Moscow Institute of Physics and Technology, Dolgoprudny, Russia. \href{mailto:1060393815@qq.com}{\nolinkurl{1060393815@qq.com}}.}}
\date{}
\maketitle

\begin{abstract}
A family $\F\subset\binom{[n]}k$ is star-complemented if, for each
$E\in\F$, all members of $\F$ disjoint from $E$ have a common point.
Frankl conjectured that, for $k\ge3$ and $n\ge3k$,
the union of two full stars with distinct centers has maximum
size among such families.
We prove the conjecture and lower the bound on $n$ from
$3k$ to $(1+\sqrt{2})k+O(1)$.
More precisely, for $k\ge3$ and $(n-k)(n-k-1)\ge2k^2$, the extremal families are exactly 
such unions.

We introduce the following generalization of Frankl's definition.
For $s\ge1$, we call $\F$ $s$-star-complemented if, for each
$E\in\F$, all members of $\F$ disjoint from $E$ can be covered
by at most $s$ points. 
This local covering condition strengthens the requirement
that $\F$ have matching number at most $s+1$. 
We prove that for $k\ge3$ and $n\ge(s+2)k$, 
every $s$-star-complemented family $\F$ satisfies 
$|\F|\le\binom nk-\binom{n-s-1}k$, with equality if and only if $\F$ is the union of $s+1$ full stars with distinct centers.

We obtain a sharp upper bound on our degree--weight function,
which assigns to each missing set $D$ the sum of the weight
it receives and the number of members disjoint from $D$.
For $s=1$, the total weight transferred by each member equals
the number of its disjoint neighbors.
For $s\ge2$, this total can be smaller even in an extremal
family.
In this case, we complete the proof by establishing a local
stability theorem.
\end{abstract}

\begin{quote}
\end{quote}

\section{Introduction}
Write $[n]=\{1,\ldots,n\}$, and let $\binom Xk$ denote the
family of $k$-subsets of a finite set $X$.
A family $\mathcal F$ is \emph{intersecting} if $F\cap F'\ne \emptyset$ for all $F,F'\in \mathcal F$, and
a nonempty family is a \emph{star} if its members have a common
point. A \emph{full star} with center $x\in[n]$ is the family
of all $k$-subsets of $[n]$ containing $x$.
Throughout this paper, the centers in a union of $r$ full stars
are understood to be distinct.

For $\F\subset\binom{[n]}k$ and $E\in\binom{[n]}k$, put
\[
 \Nbh_\F(E)=\{F\in\F:F\cap E=\emptyset\}.
\]
We call $\Nbh_\F(E)$ the {\it disjoint neighborhood} of $E$ in $\mathcal F$;
and the member of $\Nbh_\F(E)$ is called {\it disjoint neighbor} of $E$ in $\mathcal F$.
A set $T$ is a \emph{cover} of a family $\mathcal F$ if $T\cap F\ne \emptyset$ for any $F\in \mathcal F$.
 The
covering number $\tau$ of a family is the minimum size of a cover.
Frankl~\cite{Frankl} called $\F$ \emph{star-complemented} if
$\Nbh_\F(E)$ is either empty or a star for every $E\in\F$.
He conjectured that, for $k\ge3$ and $n\ge3k$,
\[
 |\F|\le\binom{n-1}{k-1}+\binom{n-2}{k-1},
\]
with equality only if $\mathcal F$ is a union of two full stars. We prove this conjecture, determine all equality
cases, and replace $n\ge3k$ by the weaker condition
$(n-k)(n-k-1)\ge2k^2$.

We extend Frankl's definition by allowing the disjoint neighborhood
of each member to be covered by at most $s$ points. For $s\ge1$, call
$\F$ \emph{$s$-star-complemented} if
$\tau(\Nbh_\F(E))\le s$ for every $E\in\F$.
Equivalently, in the $k$-uniform hypergraph with edge set $\F$,
deleting the vertices of any edge leaves a hypergraph with covering
number at most $s$. This condition is preserved under taking subfamilies.
When $s=1$, we recover Frankl's definition of a star-complemented
family. If we allow $s=0$, the condition says exactly that $\F$ is
intersecting. In this case, the Erd\H{o}s--Ko--Rado theorem~\cite{EKR}
gives $|\F|\le\binom{n-1}{k-1}$ for $n\ge 2k$, with equality only
for a full star when $n>2k$.


Note that every family with a cover $Q$ of size at most $s+1$ is
$s$-star-complemented.
In particular, for an $(s+1)$-set $Q$, define the full star union
\[
 \Ds_Q=\{E\in\tbinom{[n]}k:E\cap Q\ne\emptyset\}.
\]
This is the union of the $s+1$ full stars with centers in
$Q$, and it has size $\binom nk-\binom{n-s-1}k$. 
The cover of the disjoint neighborhood of a member may depend on the member itself.
In $\mathcal D_Q$, one may take $Q\setminus E$ for every member $E$.
Our main theorem shows that, for $n\ge(s+2)k$, every
$s$-star-complemented family of maximum size is of this form.

\begin{theorem}\label{general}
Let $k\ge3$, $s\ge1$, and $n\ge(s+2)k$ be integers.
Every $s$-star-complemented $\F\subset\binom{[n]}k$ satisfies
\[
 |\F|\le \binom nk-\binom{n-s-1}k,
\]
with equality  if and only if $\F$ is the union of
$s+1$ full stars.
\end{theorem}

Theorem~\ref{general} with $s=1$ proves Frankl's
conjecture~\cite{Frankl}. Theorem \ref{double} weakens the hypothesis on $n$.

\begin{theorem}\label{double}
Let $n\ge k\ge3$ be integers such that
$(n-k)(n-k-1)\ge2k^2$.
Every star-complemented $\F\subset\binom{[n]}k$ satisfies
\[
|\F|\le {n-1\choose k-1}+{n-2\choose k-1},
\]
 with equality if and only if $\F$ is the union of two full stars.
\end{theorem}

The hypothesis on $n$ in Theorem~\ref{double} is equivalent
to $n\ge k+\lceil(1+\sqrt{8k^2+1})/2\rceil$. Thus the smallest $n$ covered by Theorem~\ref{double} is
$(1+\sqrt{2})k+O(1)$ as $k\to\infty$, compared with $3k$
in Frankl's conjecture.

The $s$-star-complemented condition is a local strengthening
of the matching restriction $\nu(\F)\le s+1$. Here $\nu(\G)$
denotes the \emph{matching number} of $\G$, the maximum size
of a pairwise disjoint subfamily of $\G$. Indeed,
$\nu(\F)\le s+1$ if and only if $\nu(\Nbh_\F(E))\le s$ for
every $E\in\F$. In an $s$-star-complemented family, each such
neighborhood satisfies $\nu(\Nbh_\F(E))\le\tau(\Nbh_\F(E))\le s$.
In Frankl's original case $s=1$, this gives $\nu(\F)\le2$. For families with matching number at most $s+1$, the Erd\H{o}s
Matching Conjecture~\cite{Erdos} predicts the larger of two sizes,
that of a union of $s+1$ full stars and that of the complete family
on $(s+2)k-1$ points. Frankl's matching theorem
\cite{Frankl2013} gives the star-union bound for
$n\ge(2s+3)k-s-1$. 
At $n=(s+2)k$, the complete family
$\binom{[n-1]}k$ is extremal under the matching restriction and exceeds the bound in Theorem \ref{general}. However, each of its disjoint neighborhoods
has covering number $sk>s$. 
The matching restriction alone does not imply 
Theorem~\ref{general}.

Gerbner et al.~\cite{GLPPS} studied how large a family can be when
each member has at most $\ell$ disjoint neighbors. In an
$s$-star-complemented family, the disjoint neighbors of each member
can be covered by at most $s$ points. Their number is therefore at
most $\binom{n-k}{k}-\binom{n-k-s}{k}$, the maximum degree of a
union of $s+1$ full stars in the Kneser graph.
Chau et al.~\cite{CEFL} proved that, for
$n\ge10000(s+1)^5k$, these unions are the only families of their
size that minimize the maximum degree.
For $k\ge4$ and $n=3k-1$, the largest star-complemented families
are still the unions of two full stars by Theorem~\ref{double}.
The complete family $\binom{[n-1]}{k}$ is larger than such a union,
so it has a subfamily of the same size as the union with maximum
degree at most $\binom{2k-2}{k}$, strictly less than the maximum
degree $\binom{2k-2}{k-1}$ of the union.

For $k\le n\le2k+s-1$, the complete family is s-star-complemented.
Thus, all $n\ge 2k+s$ are nontrivial cases. Even the first nontrivial condition $n=2k+s$ is complicated. 
 Recall that a Steiner system $S(t,k,v)$ is a family of
$k$-subsets of a $v$-element set in which every $t$-subset lies
in exactly one member. A Steiner system $S(2,3,7)$ is a Fano plane.
Construction \ref{fano} uses the Fano plane to exceed the size of a union of $s+1$ full stars for every $k\ge3$ and $s\ge1$. 
For $s=1$ and $k=3$, Theorem~\ref{double} applies for $n\ge8$. 
The following result deal with the whole range $n\ge7$.

\begin{theorem}\label{triples}
Let $n\ge 7$ and let $\F\subset\binom{[n]}3$ be star-complemented.
Then
\[
 |\F|\le
 \begin{cases}
  28,        & n=7,\\
  (n-2)^2,   & n\ge8.
 \end{cases}
\]
Equality requires $\binom{[7]}3\setminus \F$ is a Fano plane for $n=7$; $\F$ is a union of two full stars for $n\ge 8$. 
\end{theorem}

For $s=1$ and general $k$, the following proposition gives an upper bound at the first nontrivial value $n=2k+1$.

\begin{proposition}\label{steiner}
Let $k\ge3$ and let $\F\subset\binom{[2k+1]}k$ be star-complemented. Then
\begin{equation}\label{12-2}
 |\F|\le\frac{k+1}{k+2}\binom{2k+1}{k},
\end{equation}
with equality if and only if
$\binom{[2k+1]}k\setminus\F$ is an Steiner system $S(k-1,k,2k+1)$.
\end{proposition}

The standard divisibility conditions for Steiner systems (see Hanani~\cite{Hanani1963}),
applied to $S(k-1,k,2k+1)$, imply that equality in~\eqref{12-2} requires odd $k$,
as also noted by Mendelsohn~\cite{Mendelsohn}. For fixed $t<k$, Keevash~\cite{KeevashDesigns}
proved that the usual divisibility conditions suffice for the existence of a Steiner system
$S(t,k,v)$ for all sufficiently large $v$. Here equality depends on existence
at $v=2k+1$ and $t=k-1$.

For shifted $s$-star-complemented families, Proposition~\ref{shifted} extends the bound
in Theorem~\ref{general} to all $n\ge2k+s$. A family $\F\subset\binom{[n]}k$ is \emph{shifted} if
$(F\setminus\{j\})\cup\{i\}\in\F$ whenever
$F\in\F$, $1\le i<j\le n$, $j\in F$, and $i\notin F$.
For \(1\le i<j\le n\), the shift \(S_{i\leftarrow j}(\F)\)
is obtained by replacing each \(F\in\F\) with
\((F\setminus\{j\})\cup\{i\}\) whenever \(j\in F\), \(i\notin F\),
and \((F\setminus\{j\})\cup\{i\}\notin\F\).

\begin{proposition}\label{shifted}
Let $k\ge3$, $s\ge 1$, and $n\ge2k+s$, and let $\F\subset\binom{[n]}k$ be s-star-complemented. If
$\F$ is shifted, then
\begin{equation}\label{shifted-bound}
 |\F|\le\binom{n}{k}-\binom{n-s-1}{k},
\end{equation}
with equality if and only if $\F$ is the union of
$s+1$ full stars.
\end{proposition}

Since shifts preserve
size, but may destroy the local
covering condition at some step. 
The figure shows a star-complemented family $\m H$ with $i<j$. 
But $S_{i\leftarrow j}(\m H)$ is not, since the members
disjoint from $E$ do not form a star.

\begin{center}
\resizebox{0.53\textwidth}{!}{%
\begin{tikzpicture}[x=1bp,y=1bp,inner sep=0pt,outer sep=0pt]
  \path[use as bounding box] (0,0) rectangle (604.8,262.8);
  \definecolor{shiftRed}{RGB}{189,75,46}
  \definecolor{shiftGray}{RGB}{138,144,153}
  \definecolor{shiftTeal}{RGB}{33,119,145}
  \definecolor{shiftInk}{RGB}{32,36,42}
  \def\beforeShift{(244.584,95.922)
    -- (244.584,157.242)
    .. controls (244.584,163.153) and (240.367,168.223) .. (234.555,169.301)
    .. controls (228.743,170.378) and (222.989,167.156) .. (220.871,161.637)
    -- (181.451,56.517)
    .. controls (179.332,50.998) and (181.452,44.754) .. (186.492,41.665)
    .. controls (191.532,38.577) and (198.059,39.523) .. (202.014,43.916)
    -- (241.434,87.716)
    .. controls (243.462,89.968) and (244.584,92.891) .. (244.584,95.922)
    -- cycle}
  \def\afterShift{(236.715,107.371)
    -- (236.11,107.586)
    -- (39.01,168.906)
    .. controls (33.157,170.808) and (26.8,168.077) .. (24.151,162.522)
    .. controls (21.501,156.967) and (23.379,150.309) .. (28.541,146.957)
    -- (186.221,41.837)
    .. controls (191.28,38.551) and (197.977,39.433) .. (202.014,43.916)
    -- (241.434,87.716)
    .. controls (244.137,90.717) and (245.188,94.857) .. (244.245,98.785)
    .. controls (243.302,102.713) and (240.486,105.924) .. (236.715,107.371)
    -- cycle}
  \def\upperMember{(115.54,236.853)
    -- (27.502,166.773)
    .. controls (22.432,162.667) and (21.464,155.311) .. (25.298,150.033)
    .. controls (29.133,144.756) and (36.428,143.403) .. (41.899,146.957)
    -- (150.961,217.037)
    .. controls (155.517,219.995) and (157.584,225.597) .. (156.041,230.805)
    .. controls (154.498,236.013) and (149.714,239.586) .. (144.282,239.586)
    -- (123.258,239.586)
    .. controls (120.448,239.586) and (117.724,238.621) .. (115.54,236.853)
    -- cycle}
  \def\bottomMember{(192.9,64.386)
    -- (68.07,64.386)
    .. controls (61.297,64.386) and (55.806,58.895) .. (55.806,52.122)
    .. controls (55.806,45.349) and (61.297,39.858) .. (68.07,39.858)
    -- (192.9,39.858)
    .. controls (197.282,39.858) and (201.33,42.196) .. (203.521,45.99)
    .. controls (205.712,49.785) and (205.712,54.46) .. (203.521,58.254)
    .. controls (201.33,62.049) and (197.282,64.386) .. (192.9,64.386)
    -- cycle}
  \def\lowerMember{(98.707,57.69)
    -- (46.147,162.81)
    .. controls (43.242,168.512) and (36.44,171.022) .. (30.527,168.572)
    .. controls (24.614,166.123) and (21.579,159.539) .. (23.556,153.452)
    -- (56.406,48.332)
    .. controls (58.048,43.279) and (62.757,39.858) .. (68.07,39.858)
    -- (87.78,39.858)
    .. controls (92.047,39.858) and (96.007,42.076) .. (98.237,45.714)
    .. controls (100.466,49.352) and (100.644,53.888) .. (98.707,57.69)
    -- cycle}
  \def\memberE{(116.101,216.302)
    -- (225.163,146.222)
    .. controls (231.026,142.415) and (238.842,143.864) .. (242.95,149.519)
    .. controls (247.059,155.173) and (246.021,163.055) .. (240.589,167.454)
    -- (152.551,237.534)
    .. controls (150.212,239.428) and (147.292,240.462) .. (144.282,240.462)
    -- (123.258,240.462)
    .. controls (117.438,240.462) and (112.312,236.634) .. (110.659,231.054)
    .. controls (109.006,225.474) and (111.221,219.471) .. (116.101,216.302)
    -- cycle}
  \foreach \panelOffset/\panel in {0/0,337.26/1}{
    \begin{scope}[shift={(\panelOffset,0)},line width=1.65bp]
      \ifnum\panel=0 \let\changedMember\beforeShift
      \else \let\changedMember\afterShift \fi
      \fill[shiftRed,opacity=.055]  \changedMember;
      \fill[shiftGray,opacity=.025] \upperMember;
      \fill[shiftTeal,opacity=.055] \bottomMember;
      \fill[shiftTeal,opacity=.055] \lowerMember;
      \fill[shiftInk,opacity=.055]  \memberE;
      \draw[shiftRed,dash pattern=on 6.6bp off 3.3bp] \changedMember;
      \draw[shiftGray] \upperMember;
      \draw[shiftTeal] \bottomMember;
      \draw[shiftTeal] \lowerMember;
      \draw[shiftInk,line width=1.9bp] \memberE;
      \foreach \x/\y in {35.22/157.242,232.32/157.242}
        \filldraw[fill=shiftInk,draw=shiftInk,line width=1.05bp]
          (\x,\y) circle[radius=2.497bp];
      \foreach \x/\y in {123.258/227.322,144.282/227.322,68.07/52.122,
                         192.9/52.122,87.78/52.122,232.32/95.922}
        \filldraw[fill=white,draw=shiftInk,line width=1.05bp]
          (\x,\y) circle[radius=2.497bp];
      \node[anchor=base west,font=\fontsize{15bp}{16bp}\selectfont]
        at (24.77,173.77) {$i$};
      \node[anchor=base west,font=\fontsize{15bp}{16bp}\selectfont]
        at (250.28,158.44) {$j$};
      \node[anchor=base west,font=\fontsize{16bp}{17bp}\selectfont]
        at (186.90,211.14) {$E$};
    \end{scope}
  }
  \draw[shiftInk,line width=1.5bp,line cap=round,line join=round]
    (268.047,151.986) -- (335.079,151.986)
    (329.879,154.586) -- (335.079,151.986) -- (329.879,149.386);
  \begin{scope}[every node/.style={anchor=base west,font=\fontsize{17bp}{18bp}\selectfont}]
    \node at (126.27,11.03) {$\mathcal H$};
    \node at (438.53,12.08) {$S_{i\leftarrow j}(\mathcal H)$};
    \node at (283.90,171.78) {$S_{i\leftarrow j}$};
  \end{scope}
\end{tikzpicture}}
\end{center}

When $k\to\infty$ and $n/k\to2$ with $n\ge2k+1$, the maximum
density of a shifted star-complemented family tends to $3/4$
by Proposition~\ref{shifted}. Construction~\ref{12-8-5} shows that the maximum
density among all star-complemented families tends to $1$.

\subsection*{Proof strategy}

Let $\F\subset\binom{[n]}k$ be $s$-star-complemented, and let
$\m D=\binom{[n]}k\setminus\F$ be the family of missing sets.
We count ordered disjoint pairs $(F,X)$ with $F\in\F$ and
$X\in\binom{[n]}k$. There are $\binom{n-k}{k}|\F|$ such pairs.
For each $D\in\m D$, let $d(D)$ be the number of members of $\F$
disjoint from $D$. Thus exactly $d(D)$ of these pairs have $X=D$. To transfer pairs within $\F$, fix a cover $C_F$ of
$\Nbh_\F(F)$ of size at most $s$ for each $F\in\F$.
If $E\in\Nbh_\F(F)$ meets $C_F$ only at $w$, put
$R=E\setminus\{w\}$. When $n\ge2k+s$, there is a point
$x\notin R\cup F\cup C_F$. Then $R\cup\{x\}$ is disjoint from
$F$ and avoids $C_F$, so it is missing. We distribute one unit
from $(F,E)$ equally among all missing $k$-sets containing $R$.
For each missing set $D$,let $f(D)$ be $d(D)$ plus the weight transferred to $D$. 
In Section~\ref{transfer}, we establish the following degree--weight function
\[
  \sum_{D\in\m D}f(D)
  =\binom{n-k}{k}|\F|-\sum_{F\in\F}m(F),
\]
where $m(F)$ counts the disjoint neighbors of $F$ meeting $C_F$
in at least two points.

For $s=1$, we have $m(F)=0$. Fix a missing set $D$. To estimate the weighted part of $f(D)$, we compare the 
weight transferred to $D$ through each $(k-1)$-subset $R$ of $D$
with the corresponding weight in the union of two full stars.
For a $(k-1)$-set $R$, we call $x\in[n]\setminus R$ an
\emph{extension point} of $R$ if $R\cup\{x\}\in\F$.
In the union of two full stars, the extension points of each
$(k-1)$-subset of a missing set are precisely the two centers.
Any $R$ contributing more weight than in the union of two full stars has at least three  extension points. We show that such an $R$ gives two
distinct two-point covers of $\Nbh_\F(D)$. Under the hypothesis of
Theorem~\ref{double}, we prove that the decrease in the upper bound
on $d(D)$ is at least
as large as the possible increase in the weighted contribution.
Finally, we prove a sharp upper bound on
$f(D)$ for every
missing set $D$, with equality when $\F$ is the union of two full stars. 

For $s\ge2$, a sharp upper bound on $f(D)$ alone no longer
suffices, since the remainder $\sum_{F\in\F}m(F)$ can be
positive even in a union of $s+1$ full stars. Suppose that $n\ge(s+2)k$
and $|\F|\ge\binom nk-\binom{n-s-1}k$. By estimating this
remainder and comparing the transfer identity with that for the
star union, we find a missing set $D$ for which $f(D)$
is large enough to force a unique $(s+1)$-point cover $Q$ of
$\Nbh_\F(D)$ in $[n]\setminus D$.
Let $m=|\F\setminus\Ds_Q|$. Using the extension points of the
$(k-1)$-subsets of $D$ and a shadow estimate, we show that
$m<\binom{n-s-3}{k-2}$. If $m>0$, Theorem~\ref{stability}
gives $|\Ds_Q\setminus \F|>sm>m$, contradicting $|\F|\ge |\Ds_Q|$.
Thus $m=0$ and hence $\F=\Ds_Q$.

\subsection*{A further application of the degree--weight method}
In subsequent work~\cite{HuangUnions}, we extend the degree--weight
method to disjoint pairs of sets of different sizes. With the assistance of ChatGPT,
we use this extension to prove a conjecture of Ellis and
Lifshitz~\cite{EllisLifshitz2019} on a problem considered by
Erd\H{o}s~\cite{Erdos1975} and Hajnal.
For each fixed $r\ge2$, we show that if $n\ge 2k+C(r)\sqrt{k}$,
then a union of $r$ intersecting families in $\binom{[n]}k$ has
maximum size if and only if it is the union of $r$ full stars
with distinct centers.
Together with a construction of Frankl and F\"uredi~\cite{FranklFuredi1986},
this shows that the threshold for $n-2k$ is of order $\sqrt{k}$.

\subsection*{Organization}

Section~\ref{transfer} develops the degree-weight argument.
In Section~\ref{degree}, we establish a sharp local bound for
star-complemented families ($s=1$) and use it to prove
Theorem~\ref{double}.
Section~\ref{general1} reduces the case $s\ge2$ of
Theorem~\ref{general} to three structural results, which we prove
in Sections~\ref{density1} and~\ref{compensating}.
Section~\ref{small-ground} proves Proposition~\ref{steiner},
Theorem~\ref{triples}, and Proposition~\ref{shifted}.
We conclude with some open questions about star-complemented families.

\section{The degree-weight function}\label{transfer}
In this section, we develop the degree-weight function, derive the transfer identity, evaluate the function for a union of full stars,
and prove the degree bounds used later. 
Let $s\ge 1$, $k\ge 3$, and $n>2k$, and let $\m F \subset {[n]\choose k}$ be s-star-complemented.
Put
\[
 \mathcal D:=\binom{[n]}k\setminus\F.
\]
We call the members of $\mathcal D$ {\it missing set}.
For $k$-set $X\subset [n]$, let $d(X):=|\Nbh_\F(X)|$.

To compare the number of members with the number of
missing sets, we count ordered disjoint pairs $(F,X)$
with $F\in\F$ and $X\in\binom{[n]}k$.
This gives
\begin{equation}\label{disjointcount}
  \binom{n-k}{k}|\F|
  =
  \sum_{D\in\m D}d(D)+\sum_{F\in\F}d(F).
\end{equation}
The first sum is already indexed by the missing sets,
whereas the second counts ordered disjoint pairs of
members.
We use the local covering condition to transfer part
of this second count to the missing sets.

For each $F\in \m F$, choose a cover $C_F \subset [n]\setminus F$ of $\m N_{\m F}(F)$ with $|C_F|\le s$. Take $C_F=\emptyset$ if $\m N_{\m F}(F)=\emptyset$. 
These $C_F$ are fixed, and if there are multiple choices for a $F\in \m F$, then we arbitrarily choose one and fix it.

Suppose that $(F,E)$ is an ordered disjoint pair of
members and $E\cap C_F=\{w\}$.
Deleting $w$ leaves a $(k-1)$-set
$R=E\setminus\{w\}$ disjoint from both $F$ and $C_F$.
Every $k$-set $R\cup\{x\}$ with
$x\notin R\cup F\cup C_F$ is disjoint from $F$ and
avoids $C_F$, so it must be missing.
When $n\ge2k+s$, at least one such point $x$ exists.

For every $R\in {[n]\choose k-1}$, define
\[
 T(R):=\{x\notin R:R\cup\{x\}\in\F\},
 \quad t_R:=|T(R)|.
\]
We call each $x\in T(R)$ an \emph{extension point} of $R$.
If $x\in [n]\setminus R$ and $R\cup \{x\}\not\in \mathcal F$, we call the $k$-set $R\cup \{x\}$ a {\it missing extension} of $R$.
There are $n-k+1-t_R$ missing extensions of $R$.

For a missing set $D\in\m D$ and a member $E\in\F$
with $|E\cap D|=k-1$, define the subfamily
\[
 \Nbh_\F(E;D):=
 \bigl\{F\in\Nbh_\F(E):
           E\cap C_F=E\setminus D\bigr\}.
\]
Thus $\Nbh_\F(E;D)$ consists of the members disjoint from $E$
whose fixed covers meet $E$ exactly at the unique point of
$E\setminus D$.
We define the \emph{degree--weight function} $f$ on $\m D$ by
\begin{equation}\label{local-function}
 f(D):=
 |\Nbh_\F(D)|
 +
 \sum_{\substack{E\in\F\\|E\cap D|=k-1}}
 \frac{|\Nbh_\F(E;D)|}{n-k+1-t_{E\cap D}}.
\end{equation}
Since $D$ is a missing set, $t_{E\cap D}<n-k+1$, and the above function is well-defined. This weighting is inspired by the classical weight function
introduced by Frankl and F\"uredi~\cite{FranklFuredi1987}.
The first term counts the ordered disjoint pairs $(F,D)$ with
$F\in\F$. The second term is a weighted sum of the sizes of
specified subfamilies of the disjoint neighborhoods of members
$E$ differing from $D$ in one element. Its coefficients are
determined by the number of times
the same ordered pair occurs as $D$ ranges over the missing sets.
Indeed, fix an ordered disjoint pair $(F,E)$ of members with
$E\cap C_F=\{w\}$, and put $R=E\setminus\{w\}$.
Then $F\in\Nbh_\F(E;D)$ for the missing extensions
$D$ of $R$, of which there are $n-k+1-t_R$.
The coefficient $1/(n-k+1-t_R)$ therefore makes this pair
contribute exactly one to $\sum_{D\in\m D}f(D)$.
In this range, after summing over $D\in\m D$, the two terms count
two parts of the same collection in~\eqref{disjointcount}:
the pairs $(F,X)$ with $X$ missing and the pairs of members
$(F,E)$ with $|E\cap C_F|=1$.

Note that $\Nbh_\F(E;D) \subset \Nbh_\F(E)$,
which is covered by $C_E$. To estimate the weighted part
of~\eqref{local-function}, we collect the pairs associated with
the same $(k-1)$-set $R$. For every $R\in\binom{[n]}{k-1}$, define
\[
 \m A(R):=
 \bigl\{(F,w):F\in\F,\ R\cap(F\cup C_F)=\emptyset,\
                    w\in C_F\cap T(R)\bigr\}.
\]
If $R\in\binom{D}{k-1}$, then every $w\in T(R)$ satisfies 
$w\not\in D$, since $D\notin\F$. For such $w$, the members of
$\Nbh_\F(R\cup\{w\};D)$ are the sets $F$ with
$(F,w)\in\m A(R)$. Hence
\[
 |\m A(R)|
 =\sum_{w\in T(R)}|\Nbh_\F(R\cup\{w\};D)|.
\]
We rewrite 
\begin{equation}\label{rho}
 \rho(D):=f(D)-d(D)
 =\sum_{R\in\binom{D}{k-1}}
          \frac{|\m A(R)|}{n-k+1-t_R}.
\end{equation}
We use~\eqref{rho} to estimate the weighted part of $f(D)$
in the subsequent arguments.

\begin{remark}\label{rho=0}
If $R\in\binom{[n]}{k-1}$ satisfies $t_R=0$, then
$\m A(R)=\emptyset$. Furthermore, for each $D\in\m D$, if $t_R=0$
for every $R\in\binom{D}{k-1}$, then $\rho(D)=0$.
\end{remark}

\begin{proposition}\label{11-5}
Let $\m F\subset {[n]\choose k}$ be $s$-star-complemented. Suppose  $R\in {[n]\choose k-1}$ and $(F,w)\in \m A(R)$. Then $
T(R)\setminus C_F\subset F.
$
In particular, $t_R\le k+s$.
\end{proposition}

\begin{proof}
If $x\in T(R)\setminus C_F$ and $x\not\in F$, then
$R\cup\{x\}\in\Nbh_\F(F)$. However, $(R\cup\{x\}) \cap C_F=\emptyset$, contradicting to the fact that $C_F$ is a cover of $\Nbh_\F(F)$. Thus $T(R)\setminus C_F\subset F$, and hence
$t_R\le k+|C_F|\le k+s$.
\end{proof}

For each $F\in\F$, define two subfamilies of its disjoint
neighborhood $\Nbh_\F(F)$ by
\begin{align*}
  \m M(F)&:=\{E\in\Nbh_\F(F): |E\cap C_F|\ge2\},
  & m(F)&:=|\m M(F)|,\\
  \m U(F)&:=\{E\in\Nbh_\F(F): |E\cap C_F|=1\},
  & u(F)&:=|\m U(F)|.
\end{align*}
Since $C_F$ is a cover of $\Nbh_\F(F)$,  we have
\begin{equation}\label{11-18-1}
  d(F)=m(F)+u(F).
\end{equation}

\begin{remark}\label{u=d}
If $\m F$ is star-complemented, then
$m(F)=0$ and $u(F)=d(F)$ for every $F\in\F$.
\end{remark}

We next rewrite the total contribution of the missing sets
in terms of ordered disjoint pairs $(F,E)$, where $F\in \m F$ and $E\in \m U(F)$.

\begin{proposition}\label{conservation}
Let $n\ge k\ge3$ and $s\ge1$, and let
$\F\subset\binom{[n]}k$ be $s$-star-complemented.
Put $\m D=\binom{[n]}k\setminus\F$. Then
\[
  \sum_{R\in\binom{[n]}{k-1}}|\m A(R)|
  =\sum_{F\in\F}u(F).
\]
If $n\ge2k+s$, then
\[
  \sum_{D\in\m D}\rho(D)
  =\sum_{R\in\binom{[n]}{k-1}}|\m A(R)|.
\]
\end{proposition}

\begin{proof}
We first prove that $\sum_R|\m A(R)|=\sum_{F\in\F}u(F)$.
If $(F,w)\in\m A(R)$, put $E:=R\cup\{w\}$, then
$E\in \F$, $F\cap E=\emptyset$, and  $E\cap C_F=\{w\}$ since $R\cap C_F=\emptyset$ by the definition of $\m A(R)$. Thus $E\in \m U(F)$.
Conversely, fix $F\in\F$ and $E\in\m U(F)$. Let $w$ be the unique point of $E\cap C_F$ and put $R:=E\setminus\{w\}$.
Then $R\cap(F\cup C_F)=\emptyset$ and
$w\in C_F\cap T(R)$, so $(F,w)\in\m A(R)$.
Thus
$$\sum_{R\in\binom{[n]}{k-1}}|\m A(R)|
  =\sum_{F\in\F}u(F).$$

Now suppose $n\ge2k+s$. Whenever $|\m A(R)|>0$, we have
$t_R\le k+s<n-k+1$ by Proposition~\ref{11-5}. Each such $R$
is therefore contained in exactly $n-k+1-t_R>0$ missing
$k$-sets. Thus
\begin{align*}
  \sum_{D\in\m D}\rho(D)
  &=\sum_{D\in\m D}\sum_{R\in\binom{D}{k-1}}
      \frac{|\m A(R)|}{n-k+1-t_R}=\sum_{\substack{R\in\binom{[n]}{k-1}\\|\m A(R)|>0}}
      \sum_{\substack{D\in\m D\\R\subset D}}
      \frac{|\m A(R)|}{n-k+1-t_R}=\sum_{R\in\binom{[n]}{k-1}}|\m A(R)|.
\end{align*}
\end{proof}

\begin{corollary}\label{11-5-2-1}
Let $k\ge3$, $s\ge1$, and $n\ge2k+s$. Let
$\F\subset\binom{[n]}k$ be $s$-star-complemented,
and put $\m D=\binom{[n]}k\setminus\F$. Then
\begin{equation*}
  \sum_{D\in\m D}f(D)
  =\binom{n-k}{k}|\F|-\sum_{F\in\F}m(F).
\end{equation*}
\end{corollary}

\begin{proof}
Using $d(F)=u(F)+m(F)$ (by \eqref{11-18-1}) and $\sum_{F\in\F}u(F)=\sum_{D\in\m D}\rho(D)$ (by  Proposition \ref{conservation}),  we get
\begin{align*}
\sum_{D\in\m D}f(D)=\sum_{F\in\F}u(F)+\sum_{D\in\m D}d(D)=\sum_{F\in\F}(d(F)-m(F))+\sum_{D\in\m D}d(D)\overset{(\ref{disjointcount})}{=}\binom{n-k}{k}|\F|-\sum_{F\in\F}m(F).
\end{align*}
\end{proof}

For $s=1$, we have $\sum_{F\in\F}m(F)=0$, Lemma \ref{sharpjoint} gives a uniform upper
bound on $f(D)$ compares the number
of members with the number of missing sets.
For $s\ge2$, the identity also records the pairs that
are not transferred, and their contribution must be
taken into account.

For positive integers $v,i,j$, denote by $T_{j}(v,i)$ the number of $i$-sets on $v$ elements meeting a fixed $j$-set, i.e.,
\[
T_{j}(v,i):=\binom vi-\binom{v-j}i.
\]

We now evaluate $f(D)$ in the
proposed extremal family $\Ds_Q$, i.e., the union of
$s+1$ full stars with centers in some $(s+1)$-set $Q$.

\begin{proposition}
Let $k\ge3$, $s\ge1$, $n\ge2k+s$, and let
$Q\in\binom{[n]}{s+1}$. Put $\F=\Ds_Q$ and
$\m D=\binom{[n]}k\setminus\Ds_Q$.
For each $F\in\F$, take $C_F=Q\setminus F$ in the
definition of $\rho$. Then, for every $D\in\m D$, we have
\begin{equation}\label{generaljointvalue}
  f(D)
  =T_{s+1}(n-k,k)+\frac{k(s+1)}{n-k-s}\,T_s(n-k,k)
  =:\eta.
\end{equation}
In particular, when $s=1$,
\[
  \eta=\frac{2n-k-1}{n-k-1}\binom{n-k-1}{k-1}.
\]
\end{proposition}

\begin{proof}
Let $D\in \m D$.
Since $D$ is disjoint
from $Q$, its disjoint neighbors are the $k$-subsets
of $[n]\setminus D$ meeting $Q$. Thus
$$d(D)=T_{s+1}(n-k,k).$$
Fix $R\in\binom D{k-1}$. Since $R$ is disjoint from $Q$, for any element $w$,
 $R\cup \{w\}\in\Ds_Q$ only if $w\in Q$. Hence $T(R)=Q$.
 For each $w\in Q$, if a set  $F\in \Ds_Q$ with $(F,w)\in\m A(R)$, then $F\cap (R\cup\{w\})=\emptyset$ and  $F\cap (Q\setminus\{w\})\ne \emptyset$.
There are $T_s(n-k,k)$ such sets, so
$|\m A(R)|=(s+1)T_s(n-k,k)$. Since $t_R=s+1$ for each of
the $k$ choices of $R$, \eqref{rho} gives
\begin{equation*}
  f(D)
  =T_{s+1}(n-k,k)+\frac{k(s+1)}{n-k-s}\,T_s(n-k,k).
\end{equation*}
For $s=1$, a direct calculation gives
\[
  \eta=\frac{2n-k-1}{n-k-1}\binom{n-k-1}{k-1}.
\]
\end{proof}

We return to an arbitrary $s$-star-complemented family.
The extension sets used in the weighted part of $f(D)$ 
provide covers of $\Nbh_\F(D)$, and hence restrict
$d(D)$.

\begin{lemma}\label{degrees}
Let $k\ge3$, $s\ge1$, and $n-k\ge s+1$. Let
$\F\subset\binom{[n]}k$ be $s$-star-complemented,
and put $\m D=\binom{[n]}k\setminus\F$.
Fix $D\in\m D$. The following statements hold.
\begin{itemize}
\item[(i)] For every $R\in\binom D{k-1}$, each $x\in T(R)$
belongs to an $(s+1)$-element cover of $\Nbh_\F(D)$ in
$[n]\setminus D$. Consequently, if $t_R>0$ for some such $R$, then
\[
  d(D)\le T_{s+1}(n-k,k),
\]
with equality only if $\Nbh_\F(D)$ is the union of
$s+1$ full stars on $[n]\setminus D$.

\item[(ii)] If $\Nbh_\F(D)$ has two distinct $(s+1)$-element
covers in $[n]\setminus D$, then
\[
  d(D)\le T_{s+1}(n-k,k)-\binom{n-k-s-2}{k-1}.
\]
\end{itemize}
\end{lemma}

\begin{proof}
For (i), fix $R\in\binom D{k-1}$ and $x\in T(R)$, and put
$F:=R\cup\{x\}$.
Then $F\in \m F$.
 Since $D\notin\F$, $x\notin D$.
For every $E\in\Nbh_\F(D)$, if $x\not\in E$, then $E\cap F=\emptyset$,
and hence $E\cap (C_F\setminus D)\ne \emptyset$. Thus
$\{x\}\cup(C_F\setminus D)$ is a cover of $\Nbh_\F(D)$, and $|\{x\}\cup(C_F\setminus D)|\le s+1$.
Choose an $(s+1)$-set $Q$ in $[n]\setminus D$ such that $\{x\}\cup(C_F\setminus D) \subset Q$.
Then $Q$ is an $(s+1)$-element cover of $\Nbh_\F(D)$ with $x\in Q$.
Consequently, $d(D)=|\Nbh_\F(D)|\le T_{s+1}(n-k,k)$, which gives the bound and its equality condition.

For (ii), let $Q_1,Q_2$ be two distinct $(s+1)$-element
covers of $\Nbh_\F(D)$ in $[n]\setminus D$.
Then $|Q_1\cup Q_2|\ge s+2$.
Consequently,
$d(D)=|\Nbh_\F(D)|\le T_{s+1}(n-k,k)-\binom{n-k-(s+2)}{k-1}$.
\end{proof}

We next bound $d(D)$ without assuming that a $(k-1)$-subset of $D$ has an extension point.
We begin with the following classical matching bound.

\begin{proposition}[Frankl \cite{Frankl1987}]\label{weakmatching}
Let $s\ge 0$ and $m\ge(s+2)k$ be integers. If
$\mathcal G\subset\binom{[m]}k$ satisfies $\nu(\mathcal G)\le s+1$,
then
\[
 |\mathcal G|\le (s+1)\binom{m-1}{k-1}.
\]
\end{proposition}

\begin{lemma}\label{coarse}
Let $s\ge 1$, $m\ge k$, and let $\G\subset \binom{[m]}k$ be s-star-complemented.
Then
$$|\G|\le(s+1)\binom{m-1}{k-1}.$$
\end{lemma}
\begin{proof}
Since $\m G$ is s-star-complemented, $\nu(\m G)\le s+1$.
For $m\ge(s+2)k$, the desired bound follows directly from Proposition~\ref{weakmatching}.
For $m\le (s+1)k$, we have $|\m G|\le {m\choose k}\le (s+1){m-1\choose k-1}$, as required.
Now we may assume $(s+1)k < m<(s+2)k$.
For each $G\in \m G$, the s-star-complemented property forces $G$ has at most ${m-k\choose k}-{m-k-s\choose k}$ disjoint neighbors in $\m G$, so there are at least
$\binom{m-k-s}k$ members disjoint with $G$ in ${[m]\choose k}\setminus \m G$.
On the other hand, for each $D\in {[m]\choose k}\setminus \m G$, there are at most ${m-k\choose k}$ members that disjoint with $D$.
Counting all pairs $(G,D)$ satisfying $G\in \G$, $D \not\in \G$ and $D\cap G=\emptyset$ gives
\begin{equation}\label{11-15-1}
 |\G|\binom{m-k-s}k
 \le\left(\binom mk-|\G|\right)\binom{m-k}k.
\end{equation}
Using
$${m-k-s\choose k}\ge {m-k\choose k}-s{m-k-1\choose k-1}  \text{ and } m<(s+2)k, $$
yields
$$ \frac{{m-k-s\choose k}}{{m-k\choose k}}\ge 1-\frac{sk}{m-k}=\frac{m-(s+1)k}{m-k}\ge \frac{m-(s+1)k}{(s+1)k}.$$
Combining this with (\ref{11-15-1}), we have
\[
|\m G|\le \frac{(s+1)k}{m}{m\choose k}=(s+1){m-1\choose k-1}.
\]
\end{proof}

We have the following corollary.
\begin{corollary}\label{11-5-3}
Let $k\ge3$, $s\ge1$, and $n>2k$. Let
$\F\subset\binom{[n]}k$ be $s$-star-complemented,
and put $\m D=\binom{[n]}k\setminus\F$.
For every $D\in\m D$, we have
$$d(D)\le (s+1)\binom{n-k-1}{k-1}.$$
\end{corollary}

\begin{proof}
Note that $d(D)=|\m N_{\m F}(D)|$ and $n-k\ge k$, and the subfamily $\m N_{\m F}(D) \subset \m F \cap {[n]\setminus D \choose k}$ is s-star-complemented.
Then Lemma~\ref{coarse} gives $d(D)\le (s+1)\binom{n-k-1}{k-1}$.
\end{proof}

\section{Star-complemented families}\label{degree}
In this section, we consider the case $s=1$ and $(n-k)(n-k-1)\ge 2k^2$.
We prove a sharp upper bound on $f(D)$ for each missing set $D$ and use it to prove 
Theorem \ref{double}.

\subsection{A sharp local bound}
 We first bound $d(D)$. If $x$ is an extension point of a
$(k-1)$-subset of $D$, then Lemma~\ref{degrees}(i) shows that
$\Nbh_\F(D)$ can be covered by $x$ and one other point.
The following lemma shows that if one such $(k-1)$-subset has
at least three extension points, we can use two distinct covers
of size two to refine the bound on $d(D)$.

\begin{lemma}\label{degree1}
Let $k\ge3$ and $n\ge2k+1$, and let
$\F\subset\binom{[n]}k$ be star-complemented, and put $D\in\binom{[n]}k\setminus\F$.
If $t_R\ge3$ for some $R\in\binom{D}{k-1}$, then
\begin{equation}\label{penalty}
  d(D)\le\binom{n-k-1}{k-1}+\binom{n-k-3}{k-2}.
\end{equation}
If, in addition, $n\ge2k+3$ and equality holds in~\eqref{penalty},
then there are distinct points $x,y,z\in[n]\setminus D$ such that
\begin{equation}\label{local-form}
  \Nbh_\F(D)=
  \bigl\{F\in\tbinom{[n]\setminus D}{k}:
         x\in F\text{ or }\{y,z\}\subset F\bigr\}.
\end{equation}
The only two-element covers of $\Nbh_\F(D)$ are $\{x,y\}$ and $\{x,z\}$.
\end{lemma}

\begin{proof}
Fix some $R\in {D\choose k-1}$ with $t_R\ge 3$.
By Lemma~\ref{degrees}(i), every element of $T(R)$ belongs to a two-element
cover of $\m N_{\m F}(D)$ contained in $[n]\setminus D$. Then there are at least two distinct such covers
$C_1,C_2$. So $|C_1\cup C_2|\ge3$.
By Lemma~\ref{degrees}(ii), we get ~\eqref{penalty}, since
$
  T_2(n-k,k)-\binom{n-k-3}{k-1}
  =\binom{n-k-1}{k-1}+\binom{n-k-3}{k-2}.
$

Suppose $n\ge2k+3$ and that (\ref{penalty}) holds with equality.
Counting the $k$-subsets of $[n]\setminus D$ meeting both covers $C_1$ and $C_2$ gives
\[
\begin{aligned}
d(D)
&\le \binom{n-k}{k}-2\binom{n-k-2}{k}
     +\binom{n-k-|C_1\cup C_2|}{k}\\
&\le \binom{n-k}{k}-2\binom{n-k-2}{k}
     +\binom{n-k-3}{k}\\
&= \binom{n-k-1}{k-1}+\binom{n-k-3}{k-2}.
\end{aligned}
\]
Since
$\binom{n-k-3}k-\binom{n-k-4}k
=\binom{n-k-4}{k-1}>0$,
equality in the second inequality forces
$|C_1\cup C_2|=3$.
Write $C_1=\{x,y\}$ and $C_2=\{x,z\}$, where $x,y,z$ are
distinct. Equality in the first inequality means that $\m N_{\m F}(D)$
consists of all $k$-subsets of $[n]\setminus D$ meeting both
covers. This gives~\eqref{local-form}.

Consider any two-element cover $C$ of $\m N_{\m F}(D)$.
Since $n-k\ge k+3$ and (\ref{local-form}), a two-element set avoiding $x$ misses a $k$-set containing
$x$ in $\m N_{\m F}(D)$. So $x\in C$. If $C\cap \{y,z\}=\emptyset$, then there is a $k$-set containing $\{y,z\}$  and avoiding $C$ in $\m N_{\m F}(D)$, a contradiction.
So $C=\{x,y\}$ or $\{x,z\}$.
\end{proof}

To bound $\rho(D)$, we first estimate
$|\m A(R)|$ in terms of $t_R$. 
\begin{proposition}\label{11-5-2}
Let $n\ge 2k+1$, and let $\m F \subset {[n]\choose k}$ be star-complemented.
For each $R\in {[n]\choose k-1}$, we have
\[
 |\m A(R)|\le
 \begin{cases}
 \displaystyle \binom{n-k-1}{k-1},&t_R=1,\\[6pt]
 \displaystyle t_R\binom{n-k+1-t_R}{k+1-t_R},
                                      &2\le t_R\le k+1,\\[6pt]
 0,&t_R=0\text{ or }t_R\ge k+2.
 \end{cases}
\]
\end{proposition}
\begin{proof}
Let $R\in {[n]\choose k-1}$.
If $t_R=0$, then $\m A(R)=\emptyset$, and $|\m A(R)|=0$.
Assume $t_R\ge 1$.
By Proposition \ref{11-5},
If there is a pair $(F,w)\in \m A(R)$, then
$T(R)\setminus \{w\}\subset F$, moreover, this implies $t_R\le k+1$. So if $t_R\ge k+2$, we also have $\m A(R)=\emptyset$, and $|\m A(R)|=0$. We may next assume $t_R\le k+1$.

Suppose $t_R=1$. There is exactly one element $w$  such that $R':=R\cup \{w\}\in \m F$.
Then
\[
\{F: (F,w)\in \m A(R)\} \subset \m N_{\m F}(R').
\]
We conclude $|\m A(R)|\le |\m N_{\m F}(R')|\le {n-k-1\choose k-1}$, where the last inequality holds by the star-complemented property.

Consider $2\le t_R\le k+1$. There are $t_R$ choices for $w$.
Fix arbitrary $w\in T(R)$.
If $(F,w)\in\m A(R)$, then $C_F=\{w\}$ since $s=1$.
Proposition~\ref{11-5} therefore gives
$T(R)\setminus\{w\}\subset F$, and hence $t_R\le k+1$.
 So there are at most ${n-k-t_R+1\choose k-t_R+1}$ choices for $F$ to be counted in $\m A(R)$. Thus, $|\m A(R)|\le t_R\binom{n-k+1-t_R}{k+1-t_R}$.
\end{proof}

In the union of two full stars, the extension points of each
$(k-1)$-subset of a missing set are precisely the two centers.
For $t_R=0$ the summand in \eqref{rho} vanishes. For $t_R=1$,
the bound on $|\m A(R)|$ in Proposition~\ref{11-5-2} is half
the bound for $t_R=2$, and the denominator is larger. Thus only
an $R$ with $t_R\ge3$ can contribute more than in the two-star
example. Such an $R$ gives the sharper bound~\eqref{penalty}
on $d(D)$ by Lemma~\ref{degree1}. The following lemma shows
that $f(D)$ is at most the value in
\eqref{generaljointvalue} for $s=1$.

\begin{lemma}\label{sharpjoint}
Let $n\ge k\ge3$ satisfy $(n-k)(n-k-1)\ge2k^2$, and let
$\F\subset\binom{[n]}k$ be star-complemented. Put
$\m D=\binom{[n]}k\setminus\F$. Then for every $D\in\m D$, we have
\begin{equation}\label{joint}
 f(D)\le\frac{2n-k-1}{n-k-1}\binom{n-k-1}{k-1},
\end{equation}
where equality holds only if
\begin{equation}\label{joint1}
 d(D)=\binom{n-k-1}{k-1}+\binom{n-k-2}{k-1},
 \qquad t_R=2\quad\text{for every }R\in\binom D{k-1}.
\end{equation}
\end{lemma}
\begin{proof}
We first show the following claim, which holds for every $R\in {[n]\choose k-1}$.
\begin{claim}\label{11-8}
If $t_R\le 2$, then
\[\frac{|\m A(R)|}{n-k+1-t_R}\le \frac{2}{n-k-1}{n-k-1\choose k-1}.\]
Equality holds only if $t_R=2$.
\end{claim}
\begin{proof}
Using Proposition \ref{11-5-2}, if $t_R=0$, then $|\m A(R)|=0$, and $\frac{|\m A(R)|}{n-k+1-t_R}=0<\frac{2}{n-k-1}{n-k-1\choose k-1}$; if $t_R=1$, then $\frac{|\m A(R)|}{n-k+1-t_R}\le \frac{1}{n-k}{n-k-1\choose k-1}<\frac{2}{n-k-1}{n-k-1\choose k-1}$; if $t_R=2$, then $\frac{|\m A(R)|}{n-k+1-t_R}\le \frac{2}{n-k-1}{n-k-1\choose k-1}$.
\end{proof}

If $t_R=0$ for every $R\in\binom D{k-1}$, then $\rho(D)=0$ by Remark~\ref{rho=0}.
Combining with Corollary \ref{11-5-3}, yields
$$f(D)=d(D)\le 2{n-k-1\choose k-1}<\frac{2n-k-1}{n-k-1}\binom{n-k-1}{k-1},$$ since $(2n-k-1)/(n-k-1)>2$.

We may therefore assume that $t_{R_0}>0$ for some
$R_0\in\binom D{k-1}$.
By Lemma~\ref{degrees}(i), we have
\begin{equation}\label{degree2}
  d(D)\le T_2(n-k,k)
       =\binom{n-k-1}{k-1}+\binom{n-k-2}{k-1},
\end{equation}
with equality only if $\Nbh_\F(D)$ is the union
of two full stars on $[n]\setminus D$.

Suppose first $t_R\le 2$ for every $R\in {D\choose k-1}$.
By Claim~\ref{11-8}, $\rho(D)\le \frac{2k}{n-k-1}{n-k-1\choose k-1}$.
Combining with (\ref{degree2}), gives
\[
 f(D)
\le\binom{n-k-1}{k-1}+\binom{n-k-2}{k-1}+\frac{2k}{n-k-1}{n-k-1\choose k-1}
 =\frac{2n-k-1}{n-k-1}\binom{n-k-1}{k-1},
\]
with equality requires $d(D)=T_2(n-k,k)$ and
equality in Claim~\ref{11-8} for every $R\in\binom D{k-1}$.
The latter forces $t_R=2$ for every such $R$, giving~\eqref{joint1}.

Now suppose that $t_{R_1}\ge3$ for some
$R_1\in\binom D{k-1}$.
By~\eqref{penalty},
$d(D)\le {n-k-1\choose k-1}+{n-k-3\choose k-2}$.
To get (\ref{joint}), it suffices to prove that
\begin{equation}\label{term}
 \frac{|\m A(R)|}{n-k+1-t_R}
 \le
 \frac{2}{n-k-1}\binom{n-k-1}{k-1}
 +\frac1k\binom{n-k-3}{k-1}
 \quad\text{for every }R\in\binom D{k-1}.
\end{equation}

Fix $R\in\binom D{k-1}$. Since $n-k\ge k+2$, we have $\binom{n-k-3}{k-1}>0$.
If $t_R\le2$, then ~\eqref{term} is strict by Claim \ref{11-8}.
If $t_R\ge k+2$, then $|\m A(R)|=0$ by Proposition \ref{11-5-2}.
So it remains to consider $3\le t_R\le k+1$. Our hypothesis implies
\begin{equation}\label{11-8-1}
3(n-2k)>k+1.
\end{equation}
Indeed, otherwise $n-k\le(4k+1)/3$, giving
$
 (n-k)(n-k-1)
 \le\frac{(4k+1)(4k-2)}9<2k^2,
$
a contradiction.

\begin{claim}\label{11-8-3}
If $3\le t_R\le k+1$, then
\begin{equation}\label{11-8-2}
 \frac{|\m A(R)|}{n-k+1-t_R}
 \le
 \frac{3}{n-k-2}
 \binom{n-k-2}{k-2}.
\end{equation}
Equality holds only if $t_R=3$.
\end{claim}

\begin{proof}
For $3\le t\le k$, by (\ref{11-8-1}), we have $t(n-2k)>k+1$. Consequently,
\[
 \frac{t+1}{n-k-t}\binom{n-k-t}{k-t}
 <
 \frac{t}{n-k+1-t}\binom{n-k+1-t}{k+1-t}.
\]
Combining with $3\le t_R\le k+1$, the upper bound (\ref{11-8-2}) holds,
with strict inequality when $t_R\ge4$.
\end{proof}

Comparing (\ref{term}) and (\ref{11-8-2}), we have
\begin{equation}\label{compensation}
\begin{aligned}
 &\frac{2}{n-k-1}\binom{n-k-1}{k-1}
  +\frac1k\binom{n-k-3}{k-1}
  -\frac{3}{n-k-2}\binom{n-k-2}{k-2}\\
 &\qquad =
 \frac{(n-k)(n-k-1)-2k^2}
      {k(n-k-1)(n-k-2)}
 \binom{n-k-1}{k-1}
 \ge0.
\end{aligned}
\end{equation}
This proves~\eqref{term}, with strict inequality unless $t_R=3$ in view of Claim \ref{11-8-3}. So we get ~\eqref{joint}.

Suppose that~\eqref{joint} holds with equality.
Then equality is required in~\eqref{penalty},
in~\eqref{term} for every $R$,
and in the last inequality of~\eqref{compensation}.
Hence $(n-k)(n-k-1)=2k^2$, $d(D)=\binom{n-k-1}{k-1}+\binom{n-k-3}{k-2}$, and $t_R=3$ for every $R\in\binom D{k-1}$.
As $n$ is an integer, $(n-k)(n-k-1)=2k^2$ forces $n\ge2k+3$.
Lemma~\ref{degree1} gives three distinct points
$x,y,z$ satisfying~\eqref{local-form}.
Let $C$ be a two-element cover of
$\Nbh_\F(D)$ in $[n]\setminus D$. Since $n-k-2\ge k$,
any point or pair in $[n]\setminus(D\cup C)$ can be extended
to a $k$-set in $[n]\setminus(D\cup C)$. By~\eqref{local-form},
this forces $x\in C$ and $C\cap\{y,z\}\ne\emptyset$.

Thus the only two-element covers are $\{x,y\}$ and $\{x,z\}$.
By Lemma~\ref{degrees}(i), every point of $T(R)$
belongs to one of these covers.
Since $t_R=3$, it follows that
$T(R)=\{x,y,z\}$ for every $R\in\binom D{k-1}$.

By \eqref{local-form}, there is $F \in \Nbh_\F(D)$ satisfying $F\cap \{x,y,z\}=\{x\}$.
For every $u\in D$, both
$(D\setminus\{u\})\cup\{y\}$ and
$(D\setminus\{u\})\cup\{z\}$
are disjoint neighbours of $F$.
Their total intersection is empty, contradicting the
star-complemented condition.
\end{proof}

\subsection{Proof of Theorem \ref{double}}\label{mainproof}
\begin{proof}

Since $s=1$, Remark~\ref{u=d} gives $m(F)=0$ for every $F\in\F$.
As $n\ge2k+1$, applying Corollary~\ref{11-5-2-1} and Lemma~\ref{sharpjoint}, we obtain
\[
  \binom{n-k}{k}|\F|
  =\sum_{D\in\m D}f(D)
  \le\frac{2n-k-1}{n-k-1}\binom{n-k-1}{k-1}
       \left(\binom nk-|\F|\right).
\]

Thus
\begin{equation}\label{11-9-1}
 |\F|\le\binom nk-\binom{n-2}k.
\end{equation}

Suppose (\ref{11-9-1}) holds with equality. Then $|\m D|=\binom{n-2}k$; for each $D\in \m D$, we have (\ref{joint1}), and (\ref{joint}) holds with equality.

We first show that for each $D\in\m D$, all
$R\in {D\choose k-1}$ have the same two extension points.
 By~\eqref{joint1} and Lemma~\ref{degrees}(i), $\Nbh_\F(D)$ is the union
of two full stars on $[n]\setminus D$. Denote by $C_D$ the set of their centers (so $C_D\subset [n]\setminus D$ is a two-element set).
We claim that $C_D$ is the only two-element cover of $\Nbh_\F(D)$.
Indeed, suppose that $P$ is a two-element cover distinct
from $C_D$, since $n-k\ge k+2$, we have
$\binom{n-k-3}{k-1}>0$,
therefore $d(D)<T_2(n-k,k)$ by Lemma~\ref{degrees}(ii),
contrary to~\eqref{joint1}.
By Lemma~\ref{degrees}(i), $T(R)\subset C_D$ for every
$R\in\binom D{k-1}$.
As $t_R=2$ by (\ref{joint1}) $T(R)=C_D$ for every
$R\in\binom D{k-1}$.

Fix $D\in\m D$ and put $C=C_D$.
We now show that $\m D=\binom{[n]\setminus C}k$.
We prove by induction on $|E\setminus D|$ that every
$E\in\binom{[n]\setminus C}k$ belongs to $\m D$
and satisfies $C_E=C$.
The basic case $|E\setminus D|=0$, i.e., $E=D$ is immediate.
Suppose that $E\ne D$, and choose
$u\in E\setminus D$ and $z\in D\setminus E$.
Put $D':=(E\setminus\{u\})\cup\{z\}$ and $R:=E\cap D'$.
Then $D'$ avoids $C$ and
$|D'\setminus D|=|E\setminus D|-1$.
The induction hypothesis therefore gives
$D'\in\m D$ and $C_{D'}=C$.
Since $R\in\binom{D'}{k-1}$, we have $T(R)=C$.
As $u\in E$ and $E$ avoids $C$, we have $u\notin T(R)$.
Thus $E=R\cup\{u\}\in\m D$.
Moreover, since $R\in\binom E{k-1}$, we obtain
$C_E=T(R)=C$, completing the induction.
This implies
$\binom{[n]\setminus C}k\subset\m D$.
Both families have size $\binom{n-2}k$, so
$\m D=\binom{[n]\setminus C}k$.
Consequently, $\m F=\{F\in {[n]\choose k}: F\cap C\ne \emptyset\}$, as required.
\end{proof}

\section{Reduction of Theorem~\ref{general}}\label{general1}
Assume $s\ge2$, let $k\ge3$, $n\ge(s+2)k$, and let
$\F\subset\binom{[n]}k$ be $s$-star-complemented and put
$\m D=\binom{[n]}k\setminus\F$.
By Proposition~\ref{conservation}, $\sum_{D\in\m D}\rho(D)$
counts the ordered disjoint pairs $(F,E)$ in $\m F$ satisfying
$|E\cap C_F|=1$. The remaining $\sum_{F\in\F}m(F)$ pairs
satisfy $|E\cap C_F|\ge2$. For each such pair, deleting any
element from $E$ leaves a $(k-1)$-set meeting $C_F$. All its
extensions already meet $C_F$, so this cover cannot force any
of them to be missing. This occurs even in the union $\Ds_Q$
of $s+1$ full stars, with $C_F=Q\setminus F$. There the
remaining $(k-1)$-set meets $Q$, so all its extensions belong
to $\Ds_Q$.

In $\Ds_Q$, every $(k-1)$-subset $R$ contained in a missing set has
$T(R)=Q$. When $|\F|\ge T_{s+1}(n,k)$, it is natural to ask whether
some missing set has a $(k-1)$-subset whose $s+1$ extension
points can serve as candidate centers for $\F$.
Proposition~\ref{density}, proved in Section~\ref{density1},
gives such a $(k-1)$-set $R_0$ and shows that $T(R_0)\cup R$
covers $\F$ for most $(k-1)$-sets $R$ disjoint from
$R_0\cup T(R_0)$.

For disjoint sets $P,U\subset[n]$ with $|P|=s+1$, put
\[
  \mathcal B_P(U):=
  \left\{T\in\binom{U}{k-1}:
    P\cup T\text{ does not cover }\F\right\}.
\]

\begin{proposition}\label{density}
Let $k\ge3$, $s\ge2$, and $n\ge(s+2)k$. Let
$\F\subset\binom{[n]}k$ be $s$-star-complemented,
and put $\m D=\binom{[n]}k\setminus\F$.
Suppose that $|\F|\ge T_{s+1}(n,k)$. Then there exist
$D\in\m D$ and $R_0\in\binom{D}{k-1}$ such that
$|T(R_0)|=s+1$, and $T(R_0)\cup R_0$ is a cover of $\F$.
Moreover, with $U=[n]\setminus(T(R_0)\cup R_0)$, we have
\begin{equation}\label{11-25-3}
  |\mathcal B_{T(R_0)}(U)|<\frac{1}{s+1}\binom{|U|-1}{k-1}.
\end{equation}
\end{proposition}

We apply the following lemma with $R_0$ as in
Proposition~\ref{density} and $Q=T(R_0)$ to bound
$|\F\setminus\Ds_Q|$.

\begin{lemma}\label{exceptions}
Let $k\ge3$, $s\ge2$, and $n\ge(s+2)k$, and let $\m F\subset {[n]\choose k}$ be s-star-complemented.
Let $Q, R_0\subset [n]$ be disjoint sets with $|Q|=s+1$
and $|R_0|=k-1$, and put $U=[n]\setminus(Q\cup R_0)$.
Suppose that $Q\cup R_0$ is a cover of $\F$ and that
$
  |\mathcal B_Q(U)|<\frac{1}{s+1}\binom{|U|-1}{k-1}.
$
If $\m F \not\subset \Ds_Q$, then $k\ge s+3$, and
\[
|\F\setminus\Ds_Q|<\binom{n-s-3}{k-2}.
\]
\end{lemma}

The bound on $|\F\setminus\Ds_Q|$ in Lemma~\ref{exceptions}
allows us to apply the following local stability theorem.

\begin{theorem}\label{stability}
Let $k\ge3$, $s\ge1$, and $n\ge(s+2)k$, and let
$\F\subset\binom{[n]}k$ be $s$-star-complemented.
Let $Q\in\binom{[n]}{s+1}$. If
$
  0<|\F\setminus\Ds_Q|\le\binom{n-s-3}{k-2},
$
then
\begin{equation}\label{stability1}
  |\Ds_Q\setminus\F|>s\,|\F\setminus\Ds_Q|.
\end{equation}
\end{theorem}

We prove Lemma~\ref{exceptions} and Theorem~\ref{stability}
in Section~\ref{compensating}. We now give the proof of Theorem~\ref{general}.

\begin{proof}[Proof of Theorem~\ref{general}]
Note that $n\ge3k$ implies $(n-k)(n-k-1)\ge2k^2$. Then, for $s=1$, the result follows from Theorem~\ref{double}.
Suppose $s\ge2$ and $|\F|\ge T_{s+1}(n,k)$.
Choose $R_0$ as in Proposition~\ref{density} and put $Q=T(R_0)$. For $k\le s+2$,
Lemma~\ref{exceptions} gives $\F\subset\Ds_Q$ immediately.
For $k\ge s+3$, the same lemma bounds $|\F\setminus\Ds_Q|$
within the range of Theorem~\ref{stability}. Inequality~\eqref{stability1}
forces $|\F\setminus\Ds_Q|=0$. Thus the assumption $|\F|\ge T_{s+1}(n,k)=|\Ds_Q|$
gives $\F=\Ds_Q$.
Conversely, if $\F=\Ds_Q$, then $Q\setminus F$ covers
$\Nbh_\F(F)$ for each $F\in\F$ and has size at most $s$.
\end{proof}

\section{Proof of Proposition~\ref{density}}\label{density1}
Throughout this section, $\eta$ is defined by~\eqref{generaljointvalue}. When $n\ge 2k+s$
and $\F$ is the union of $s+1$ full stars with center $Q$,
choosing $C_F=Q\setminus F$ for each $F\in\F$ gives
$f(D)=\eta$ for every missing set $D$.
We first prove the following inequality for $\eta$.

\begin{proposition}\label{noextensions}
Let $n,k,s$ be integers with $k\ge2$, $n\ge2k$, and
$1\le s<n-k$. Then
\[
  (s+1)\binom{n-k-1}{k-1}
  <\eta-\frac{s(k-1)}{n-k-s}\binom{n-k-s-1}{k-1}.
\]
\end{proposition}

\begin{proof}
Since $k\binom{a}{k}=a\binom{a-1}{k-1}$,
\[
  \eta-\frac{(s+1)(n-k)}{n-k-s}\binom{n-k-1}{k-1}
  =T_{s+1}(n-k,k)-(s+1)\binom{n-k-s-1}{k-1}.
\]
Take $[s+1]$ as the set of centers. The right-hand side counts the $k$-sets in $[n-k]$ that meet
at least two of the $s+1$ centers. For $j=1,2$, exactly
$\binom{s+1}{j}\binom{n-k-s-1}{k-j}$ sets
$A\in\binom{[n-k]}{k}$ satisfy $|A\cap[s+1]|=j$. Hence
\begin{align*}
  T_{s+1}(n-k,k)-(s+1)\binom{n-k-s-1}{k-1}
  &\ge \binom{s+1}{2}\binom{n-k-s-1}{k-2}\\
  &\ge s\binom{n-k-s-1}{k-2}\\
  &=\frac{s(k-1)}{n-k-s}\binom{n-k-s}{k-1}\\
  &\ge\frac{s(k-1)}{n-k-s}\binom{n-k-s-1}{k-1}.
\end{align*}
Since $(n-k)/(n-k-s)>1$ and $\binom{n-k-1}{k-1}>0$,
the desired strict inequality follows.
\end{proof}

\begin{lemma}\label{11-24-5}
Let $k\ge3$, $s\ge2$, and $n\ge(s+2)k$, and let
$\F\subset\binom{[n]}k$ be $s$-star-complemented.
For every $D\in\binom{[n]}k\setminus\F$ and every
$R\in\binom{D}{k-1}$, we have
\begin{equation}\label{extensionbound}
 \frac{|\m A(R)|}{n-k+1-t_R}
 \le\frac{s+1}{n-k-s}\,T_s(n-k,k),
\end{equation}
with equality only if $t_R=s+1$.
\end{lemma}

\begin{proof}
If $\m A(R)=\emptyset$, then we are fine. Thus we may assume $\m A(R)\ne\emptyset$. Therefore, $T(R)\ne \emptyset$ in view of Remark \ref{rho=0}.
For each $w\in T(R)$, every $F$ satisfying $(F,w)\in \m A(R)$ belongs to $\Nbh_\F(R\cup\{w\})$.
The s-star-complemented condition gives $|\Nbh_\F(R\cup\{w\})|\le T_s(n-k,k)$ for each $w\in T(R)$. Thus
$|\m A(R)|\le t_R T_s(n-k,k)$. Consequently, if $t_R\le s$, then
\begin{equation}\label{<}
\frac{|\m A(R)|}{n-k+1-t_R}\le \frac{s}{n-k-s+1}\,T_s(n-k,k)< \frac{s+1}{n-k-s}\,T_s(n-k,k).
\end{equation}
Thus, we may next assume $t_R\ge s+1$.
Since Proposition \ref{11-5} and $\m A(R)\ne\emptyset$, $t_R\le k+s$.

For each $w\in T(R)$, and suppose $(F,w)\in\m A(R)$.
By Proposition~\ref{11-5}, $T(R)\setminus F \subset C_F$. Since $|C_F|\le s$ and $w\not\in F$, $F$  contains at least $t_R-s$ elements of $T(R)$ . Put
\[
\m B(T(R),w):=\{A: A\subset [n]\setminus(R\cup\{w\}), \, |A|=k,\, |A\cap (T(R)\setminus \{w\})|\ge t_R-s\}.
\]
Then
\begin{equation}\label{11-24-2}
|\m A(R)|\le \sum_{w\in T(R)}|\m B(T(R),w)|.
\end{equation}

For $s+1\le t\le k+s+1$, denote
\begin{equation*}
  \m B_{t}:=\left\{A\in\binom{[n-k]}{k}:
    |A\cap[t-1]|\ge t-s\right\}.
\end{equation*}
We claim
\[
|\m B(T(R),w)|=| \m B_{t_R}|.
\]
Indeed, for each $w\in T(R)$, relabel the points outside $R\cup\{w\}$
by $[n-k]$ so that $T(R)\setminus\{w\}$ corresponds to
$[t_R-1]$. After this relabeling, for the resulting family, say, $\m B'(T(R),w)$, we have $\m B'(T(R),w)= \m B_{t_R}$, so $|\m B(T(R),w)|=|\m B_{t_R}|$.
Together with (\ref{11-24-2}), we have
\begin{equation}\label{11-24-3}
|\m A(R)|\le t_R |\m B_{t_R}|.
\end{equation}
Write
\[
\delta_t:=\frac{t|\m B_t|}{n-k+1-t}.
\]
We show that
\begin{equation}\label{11-24-4}
\delta_t>\delta_{t+1}\, \text{ for every } s+1\le t < k+s.
\end{equation}
Indeed, for $s+1\le t\le k+s$,
\[
  |\m B_t|-|\m B_{t+1}|
  =\binom{t-1}{s-1}\binom{n-k-t}{k-t+s}.
\]
For $s+1\le t<k+s$, the assumptions $n\ge(s+2)k$ and
$t\ge s+1$ give $n-k-t\ge(s+1)(k+s-t)$. Hence
\[
  \frac{|\m B_{t+1}|-|\m B_{t+2}|}{|\m B_t|-|\m B_{t+1}|}
  =\frac{k+s-t}{n-k-t}
    \left(1+\frac{s-1}{t+1-s}\right)
  \le \frac{1}{s+1}\left(1+\frac{s-1}{2}\right)
  =\frac12.
\]
Thus $2(|\m B_{t+1}|-|\m B_{t+2}|)\le |\m B_t|-|\m B_{t+1}|$ for all $s+1\le t<k+s$.
Together this with $\m B_{k+s+1}=\emptyset$, we obtain
\[
  2|\m B_{t+1}|
  \le |\m B_t|-|\m B_{k+s}|
  < |\m B_t|,
\]
where the strict inequality follows from
$\m B_{k+s}=\binom{[k+s-1]}{k}\ne\emptyset$.
Since $t\ge2$ and $n-k-t\ge s(k-1)+1\ge3$,
\[
  \frac{\delta_{t+1}}{\delta_t}
  =\frac{t+1}{t}\,\frac{n-k+1-t}{n-k-t}\,
    \frac{|\m B_{t+1}|}{|\m B_t|}
  <\frac{t+1}{2t}\,\frac{n-k+1-t}{n-k-t}
  \le 1.
\]
This proves~\eqref{11-24-4}.
Since $\m B_{s+1}$ consists of all $k$-sets in $[n-k]$
meeting $[s]$, we have $|\m B_{s+1}|=T_s(n-k,k)$.
By~\eqref{11-24-3},
\[
  \frac{|\m A(R)|}{n-k+1-t_R}
  \le \delta_{t_R}\le \delta_{s+1}
  =\frac{s+1}{n-k-s}\,T_s(n-k,k),
\]
with strict inequality if $t_R>s+1$.
Combining this with (\ref{<}), equality in~\eqref{extensionbound}
requires $t_R=s+1$.
\end{proof}

\begin{proposition}\label{generaljoint}
Let $k\ge3$, $s\ge2$, and $n\ge(s+2)k$, and let
$\F\subset\binom{[n]}k$ be $s$-star-complemented.
Put $\m D=\binom{[n]}k\setminus\F$.
For every $D\in\m D$,
\[
  f(D)\le\eta,
\]
where equality only if $d(D)=T_{s+1}(n-k,k)$ and $t_R=s+1$
for every $R\in\binom{D}{k-1}$.
\end{proposition}

\begin{proof}
If $t_R=0$ for all $R\in {D\choose k-1}$,
then $\rho(D)=0$ (in view of Remark \ref{rho=0}), and Corollary~\ref{11-5-3}
gives $d(D)\le(s+1)\binom{n-k-1}{k-1}$. By Proposition \ref{noextensions},
 $d(D)+\rho(D)=d(D)<\eta$.
We may assume that there is $R\in\binom D{k-1}$ with $t_R>0$. Then Lemma~\ref{degrees}(i)
gives $d(D)\le T_{s+1}(n-k,k)$.
By Lemma \ref{11-24-5}, we have
\[
f(D)\le T_{s+1}(n-k,k)+\sum_{R\in {D\choose k-1}} \frac{|\m A(R)|}{n-k+1-t_R}
 \le T_{s+1}(n-k,k)+\frac{k(s+1)}{n-k-s}\,T_s(n-k,k)=\eta,
\]
with equality requires $d(D)=T_{s+1}(n-k,k)$ and
$t_R=s+1$ for every $R\in\binom D{k-1}$, as required.
\end{proof}

For $0\le t\le s$, let
\[
  M_t:=\left|\left\{A\in\binom{[n-k]}{k}:
             |A\cap[t]|\ge2\right\}\right|
  =\binom{n-k}{k}-\binom{n-k-t}{k}
   -t\binom{n-k-t}{k-1}.
\]
We show that
\begin{equation}\label{mt}
M_{t+1}-M_t \le s\binom{n-k-s-1}{k-2} \, \text{ for each } 0\le t <s.
\end{equation}
Indeed, using
$n-k-t-1\ge n-k-s\ge s(k-2)$, we have
\begin{align*}
  \binom{n-k-s-1}{k-2}&\ge \binom{n-k-t-1}{k-2}-(s-t)\binom{n-k-t-2}{k-3}\ge \frac{t}{s}\binom{n-k-t-1}{k-2}.
\end{align*}
Together this with $M_{t+1}-M_t=t\binom{n-k-t-1}{k-2}$, yields~\eqref{mt}.

Now we are ready to give the proof of Proposition~\ref{density}.
\begin{proof}[Proof of Proposition~\ref{density}]
For each $F \in \m F$, since $|C_F|\le s$, $m(F)\le M_s$.
Rewriting the identity in Corollary~\ref{11-5-2-1}
in terms of $M_s-m(F)$ gives
\begin{equation}\label{budget}
 \sum_{D\in\m D}f(D)
 =\left(\binom{n-k}{k}-M_s\right)|\F|
   +\sum_{F\in\F}\bigl(M_s-m(F)\bigr).
\end{equation}
Since
$|\F|\ge T_{s+1}(n,k)$,
\[
  |\m D|=\binom{n}{k}-|\F|\le\binom{n-s-1}{k}.
\]
Clearly, $\m D\ne\emptyset$. Averaging \eqref{budget} over $\m D$ gives
a set $D\in\m D$ satisfying
\begin{equation}\label{D}
 f(D)\ge
 \left(\binom{n-k}{k}-M_s\right)
 \frac{T_{s+1}(n,k)}{\binom{n-s-1}{k}} .
\end{equation}

Fix an $(s+1)$-set $Q$. In $\Ds_Q$, $C_F=Q\setminus F$ for each $F\in \Ds_Q$, and
each missing set contributes $\eta$, and $m(F)=M_{|Q\setminus F|}$.
Thus \eqref{budget} gives
\begin{equation}\label{staridentity}
 \binom{n-s-1}{k}\eta
 =\left(\binom{n-k}{k}-M_s\right)T_{s+1}(n,k)
  +\sum_{F\in\Ds_Q}\bigl(M_s-M_{|Q\setminus F|}\bigr).
\end{equation}

Fix $F\in\Ds_Q$. Since $|Q|=s+1$ and $F\cap Q\ne\emptyset$,
we have $|Q\setminus F|\le s$. Thus
\begin{equation}\label{11-24-7}
  M_s-M_{|Q\setminus F|}
  =\sum_{t=|Q\setminus F|}^{s-1}(M_{t+1}-M_t)\overset{\eqref{mt}}{\le}
    (|F\cap Q|-1)\,s\binom{n-k-s-1}{k-2}.
\end{equation}

Counting the pairs $(F,i)$ with $F\in\Ds_Q$ and $i\in F\cap Q$.
Since each $i\in Q$ belongs to
$\binom{n-1}{k-1}$ members of $\Ds_Q$, so
\[
  \sum_{F\in\Ds_Q}(|F\cap Q|-1)
  =(s+1)\binom{n-1}{k-1}-|\Ds_Q|.
\]
Since $n\ge(s+2)k$, $\binom nk\ge(s+2)\binom{n-1}{k-1}$. Together with $|\Ds_Q|=\binom nk-\binom{n-s-1}{k}$, yields
\[
  \sum_{F\in\Ds_Q}(|F\cap Q|-1)
  \le \binom{n-s-1}{k}-\binom{n-1}{k-1}
  \le \binom{n-s-1}{k}-\binom{n-s-1}{k-1}.
\]
Combining with (\ref{11-24-7}), we obtain
\begin{align*}
  \frac{1}{\binom{n-s-1}{k}}
  \sum_{F\in\Ds_Q}\bigl(M_s-M_{|Q\setminus F|}\bigr)
  \le s\binom{n-k-s-1}{k-2}
       \left(1-\frac{k}{n-k-s}\right)<\frac{s(k-1)}{n-k-s}\binom{n-k-s-1}{k-1}.
\end{align*}
Combining (\ref{D}) and (\ref{staridentity}), we get
\begin{equation}\label{nearlyjoint}
  f(D)
  \ge \left(\binom{n-k}{k}-M_s\right)
       \frac{T_{s+1}(n,k)}{\binom{n-s-1}{k}}>\eta-\frac{s(k-1)}{n-k-s}\binom{n-k-s-1}{k-1}.
\end{equation}

\begin{claim}\label{commoncover}
 $\Nbh_\F(D)$ has a unique $(s+1)$-element cover in
$[n]\setminus D$.
\end{claim}

\begin{proof}
By Corollary~\ref{11-5-3},
$
  d(D)\le (s+1)\binom{n-k-1}{k-1}<f(D),
$
where the strict inequality follows from
Proposition~\ref{noextensions} and~\eqref{nearlyjoint}.
Thus $\rho(D)>0$, so $t_R>0$ for some $R\in\binom D{k-1}$
by Remark~\ref{rho=0}.
Lemma~\ref{degrees}(i)
therefore gives an $(s+1)$-element cover of $\Nbh_\F(D)$
in $[n]\setminus D$.
By~\eqref{extensionbound},
$$\rho(D)\le \frac{k(s+1)}{(n-k-s)}T_s(n-k,k).$$
If $\Nbh_\F(D)$ had two distinct $(s+1)$-element covers in
$[n]\setminus D$, then using Lemma~\ref{degrees}(ii), we have
\begin{equation*}
 f(D)\le\eta-\binom{n-k-s-2}{k-1}.
\end{equation*}
Since $n-2k-s\ge s(k-1)$, we have
$
  \binom{n-k-s-2}{k-1}
  =\frac{n-2k-s}{n-k-s-1}\binom{n-k-s-1}{k-1}
  >\frac{s(k-1)}{n-k-s}\binom{n-k-s-1}{k-1}.
$
Thus
$f(D)\le\eta-\frac{s(k-1)}{n-k-s}\binom{n-k-s-1}{k-1}$, contradicts~\eqref{nearlyjoint}.
\end{proof}

Denote by $Q^*$ the unique $(s+1)$-element cover of $\m N_{\m F}(D)$ derived by Claim \ref{commoncover}.
By Lemma~\ref{degrees}(i),
each extension point belongs to an $(s+1)$-element cover in
$[n]\setminus D$. Thus
\begin{equation}\label{11-25-1}
 T(R)\subset Q^* \, \text{ for every } R\in\binom D{k-1}.
\end{equation}

\begin{claim}\label{11-25-2}
For any $R\in\binom D{k-1}$ and $x\in T(R)$, we have $x\in Q^*$ and $C_{R\cup \{x\}}=Q^*\setminus\{x\}$.
\end{claim}

\begin{proof}
Fix $R\in\binom D{k-1}$ and $x\in T(R)$, and put
$E:=R\cup\{x\}$. For any $F\in \Nbh_\F(D)$ with $x\not\in F$, we have
$F\cap E=\emptyset$, and hence $F\cap (C_E\setminus D)\ne \emptyset$.
Thus $\{x\}\cup(C_E \setminus D)$ is a cover of $\Nbh_\F(D)$
in $[n]\setminus D$ of size at most $s+1$.
We claim that $|\{x\}\cup(C_E\setminus D)|=s+1$ since otherwise,  it could be extended to two distinct $(s+1)$-element covers of $\Nbh_\F(D)$ (by $n-k\ge s+2$), contradicts to Claim \ref{commoncover}. Hence
$
  \{x\}\cup(C_E\setminus D)=Q^*.
$
It follows that $Q^*\setminus\{x\}\subset C_E$. Since
$|Q^*\setminus\{x\}|=s$ and $|C_E|\le s$, we obtain
$C_E=Q^*\setminus\{x\}$.
\end{proof}

Choose $R_0\in\binom D{k-1}$ maximizing $|\m A(R_0)|$. 
By~\eqref{11-25-1}, $t_R\le |Q^*|=s+1$ for every
$R\in\binom{D}{k-1}$. Thus $n-k+1-t_R\ge n-k-s$ for every such $R$,
and hence
\[
  \rho(D)
  \le \frac{1}{n-k-s}
      \sum_{R\in\binom D{k-1}}|\m A(R)|
  \le \frac{k|\m A(R_0)|}{n-k-s}.
\]
By Lemma \ref{degrees}(i), $d(D)\le T_{s+1}(n-k,k)$.
Using these two bounds in~\eqref{nearlyjoint}, we obtain
\begin{equation}\label{11-25-4}
  (s+1)T_s(n-k,k)-|\m A(R_0)|
  <\frac{s(k-1)}{k}\binom{n-k-s-1}{k-1}
  <s\binom{n-k-s-1}{k-1}.
\end{equation}

\begin{claim}
$T(R_0)=Q^*$, and $Q^*\cup R_0$ is a cover of $\m F$.
\end{claim}

\begin{proof}
For each $w\in T(R_0)$,
every $F$ with $(F,w)\in\m A(R_0)$ belongs to
$\Nbh_\F(R_0\cup\{w\})$, which is covered by $Q^*\setminus\{w\}$.
Thus each $w$ occurs in at most $T_s(n-k,k)$ pairs in $\m A(R_0)$.
If $t_{R_0}\le s$, then $|\m A(R_0)|\le sT_s(n-k,k)$, giving
\[
  (s+1)T_s(n-k,k)-|\m A(R_0)|
  \ge T_s(n-k,k)
  \ge s\binom{n-k-s}{k-1},
\]
contradicts (\ref{11-25-4}). Hence $t_{R_0}\ge s+1$.
Since $T(R_0)\subset Q^*$ and $|Q^*|=s+1$,
$T(R_0)=Q^*$.
Fix $x\in Q^*$. By Claim \ref{11-25-2},
$C_{R_0\cup\{x\}}=Q^*\setminus\{x\}$.
This implies that $Q^*\cup R_0$ is a cover of $\F$.
\end{proof}

We now prove (\ref{11-25-3}). As $T(R_0)=Q^*$, $U=[n]\setminus(Q^*\cup R_0)$.
Note that $Q^*\cap D =\emptyset$.
We have $|U|=n-k-s$.
Denote
\[
\mathcal P:=\{(A,w):  w\in Q^*, A\subset [n], |A|=k, A\cap (R_0\cup\{w\})=\emptyset,   A\cap(Q^*\setminus\{w\})\ne \emptyset\}.
\]
For each $w\in Q^*$, there are exactly $T_s(n-k,k)$ choices
for $A$.
Then $|\mathcal P|=(s+1)T_s(n-k,k)$.
If $(F,w)\in\m A(R_0)$, then $w\in T(R_0)=Q^*$ and
$F\cap(R_0\cup\{w\})=\emptyset$. Since $Q^*\cup R_0$ is a
cover of $\F$, $F \cap (Q^*\setminus\{w\})\ne \emptyset$.
Hence $(F,w)\in\mathcal P$, proving that
$\m A(R_0)\subset\mathcal P$.

For each $T\in\mathcal B_{Q^*}(U)$, choose $E\in\F$ disjoint
from $Q^*\cup T$. For any two distinct points $x,w\in Q^*$,
put $A=T\cup\{x\}$. Then $(A,w)\in\mathcal P$. If
$(A,w)\in\m A(R_0)$, Proposition~\ref{11-5} gives
$
  Q^*\setminus\{x\}=T(R_0)\setminus A\subset C_A.
$
Since $|C_A|\le s$, this forces $C_A=Q^*\setminus\{x\}$.
But $E$ is disjoint from both $A$ and $C_A$, a contradiction.
Hence $(A,w)\in\mathcal P\setminus\m A(R_0)$.
Each $T$ gives $s(s+1)$ such pairs. Then
\begin{align*}
  s(s+1)|\mathcal B_{Q^*}(U)|
  &\le |\mathcal P\setminus\m A(R_0)|=(s+1)T_s(n-k,k)-|\m A(R_0)|
   \overset{(\ref{11-25-4})}{<}s\binom{|U|-1}{k-1}.
\end{align*}
Since $Q^*=T(R_0)$, $|\mathcal B_{T(R_0)}(U)|<\frac{1}{s+1}\binom{|U|-1}{k-1}$. This proves Proposition \ref{density}.
\end{proof}

\section{Proofs of Lemma~\ref{exceptions} and Theorem~\ref{stability}}\label{compensating}
We begin with the Kruskal--Katona theorem.
For a family $\mathcal B$ of $j$-sets, its $r$-shadow
$\partial_r\mathcal B$ consists of all $r$-sets contained in
a member of $\mathcal B$. In colexicographic order, for $A, B$ of the same size, we say that $A$ precedes $B$ if $\max (A\setminus B)<\max (B\setminus A)$.
\begin{theorem}[Kruskal~\cite{Kruskal1963}, Katona~\cite{Katona1968}]
\label{KK}
Let $\mathcal B$ be a finite family of $j$-sets, and let
$\mathcal C$ consist of the first $|\mathcal B|$ $j$-sets in
colexicographic order. Then, for every $1\le r\le j$,
$
  |\partial_r\mathcal B|\ge |\partial_r\mathcal C|.
$
\end{theorem}

The local LYM inequality below follows by Sperner's shadow bound~\cite{Sperner1928} and is stated by Frankl and Katona~\cite{FranklKatona2021}.

\begin{theorem}[Local LYM inequality]\label{shadow-theorem}
Suppose that $\mathcal A\subset \binom{V}{j}$ and $i\le j$. Then
\[
  \frac{|\partial_i\mathcal A|}{\binom{|V|}{i}}
  \ge
  \frac{|\mathcal A|}{\binom{|V|}{j}}.
\]
\end{theorem}

We need the following inequality.
\begin{proposition}\label{comparison}
Let $a,q,r$ be positive integers with $a-1\ge qr$. Then
\[
  \frac{1}{q}\binom{a-1}{r}\le\binom{a-q}{r}.
\]
\end{proposition}

\begin{proof}
By direct calculation,
\[
  \binom{a-q}{r}
  \ge \binom{a-1}{r}-(q-1)\binom{a-2}{r-1}
  = \left(1-\frac{(q-1)r}{a-1}\right)\binom{a-1}{r}
  \ge \frac{1}{q}\binom{a-1}{r},
\]
where the last inequality follows from $a-1\ge qr$.
\end{proof}

\begin{proof}[Proof of Lemma~\ref{exceptions}]
Since $n\ge (s+2)k$, applying Proposition \ref{comparison}, we have
\begin{equation}\label{11-26-1}
|\m B_Q(U)|< \frac{1}{s+1}{|U|-1\choose k-1}\le {|U|-s-1\choose k-1}.
\end{equation}
 Put $\G:=\F\setminus\Ds_Q$. Then $\G \ne \emptyset$ since $\m F \not\subset \m D_Q$.  
\begin{claim}\label{12-7-1}
For each $G\in \m G$, we have ${U\setminus G\choose k-1}\subset \mathcal B_Q(U)$ and $|G\cap U|\ge s+2.$
\end{claim}
\begin{proof}
Let $G\in\G$. Since $Q\cup R_0$ covers $\F$,
$G \cap R_0\ne \emptyset$. Thus, every $(k-1)$-subset of $U\setminus G$ belongs to
$\mathcal B_Q(U)$, this proves ${U\setminus G\choose k-1}\subset \mathcal B_Q(U)$.
If $|G\cap U|\le s+1$, then 
$|\m B_Q(U)|\ge {|U|-s-1\choose k-1}$, contradicts (\ref{11-26-1}). Thus $|G\cap U|\ge s+2.$ 
\end{proof}
Note that for each $F\in \m G$, $F\cap R_0\ne\emptyset$. Then Claim \ref{12-7-1} gives $k\ge s+3$.
Denote
\[
\m I:=\{G\cap R_0: G\in \G\}.
\]
Fix an order on $U$, and let $P$ consist of its last $s+1$ points.
For each $I\in\m I$, put
\[
 \mathcal H_I=\{U\setminus G:G\in\G,\ G\cap R_0=I\},
 \qquad d_I=|U|-k+|I|.
\]
Note that $I\ne\emptyset$ for each $I\in \m I$. 
Combining $|U|=n-k-s\ge2k-2$ and $|G\cap U|\ge s+2$, yields $k-1\le d_I<|U|-s-1$. 
Every member of $\mathcal H_I$ has size $d_I$, and its $(k-1)$-subsets
belong to $\mathcal B_Q(U)$. 
Let $\mathcal C_I$ be the first $|\mathcal H_I|$ members of
$\binom U{d_I}$ in colex order. We obtain
\[
 |\partial_{k-1}\mathcal C_I|
 \overset{\text{Theorem}~\ref{KK}}{\le} |\partial_{k-1}\mathcal H_I|
 \overset{\text{Claim}~\ref{12-7-1}}{\le} |\mathcal B_Q(U)|\overset{\eqref{11-26-1}}{<}\binom{|U|-s-1}{k-1}.
\]
It follows that every member of $\mathcal C_I$ avoids $P$.
Indeed, every $d_I$-subset of $U\setminus P$ precedes (under colex order) each $d_I$-set
meeting $P$, and the $(k-1)$-shadow of all those preceding sets
is $\binom{U\setminus P}{k-1}$.


Define
\[
\widehat{\mathcal G}
:=\{I\cup(U\setminus H): I\in\m I,\ H\in\mathcal C_I\}.
\]
We claim
\[
|\widehat{\mathcal G}|=\sum_{I\in\m I}|\mathcal C_I|=|\G|.
\]
Indeed, fix arbitrary $A:=I\cup(U\setminus H)$, then $I=A\cap R_0$ and
$H=U\setminus A$. Thus different pairs $(I,H)$ give different
members of $\widehat{\mathcal G}$. 
Every member of $\widehat{\mathcal G}$ is a $k$-subset of
$[n]\setminus Q$ that contains $P$ and meets $R_0$.
Fix two points of $P$. There are $\binom{n-s-3}{k-2}$ $k$-subsets
of $[n]\setminus Q$ containing both points. At least one of these
lies entirely in $U$, since $|U|\ge k$. Hence
$|\G|<\binom{n-s-3}{k-2}$, as required.
\end{proof}

\begin{proof}[Proof of Theorem~\ref{stability}]
Write $Y:=[n]\setminus Q$ and $\G:=\F\setminus\Ds_Q$.
Then
$0<|\m G|\le {n-s-3\choose k-2}$ and $\m G \subset {Y \choose k}$.
Recall that $\mathcal B_Q(Y)\subset {Y \choose k-1}$.
Note that  for a set $R\in\binom{Y}{k-1}$, $R\in \mathcal B_Q(Y)$ if and only if $R\subset Y\setminus G$ for some $G\in\G$.
Hence
\begin{equation}\label{12-8-2}
  \mathcal B_Q(Y)
  =\partial_{k-1}\{Y\setminus G:G\in\G\}.
\end{equation}
We claim
\begin{equation}\label{stability-shadow}
  |\mathcal B_Q(Y)|
  \ge (s+1)|\G|.
\end{equation}

\begin{proof}[Proof of (\ref{stability-shadow})]
Let $\mathcal C$ consist of the first $|\G|$ members of
$\binom{[|Y|]}{|Y|-k}$ in colex order. 
Combining (\ref{12-8-2}) and Theorem~\ref{KK}, we get
\begin{equation*}
|\mathcal B_Q(Y)|\ge|\partial_{k-1}\mathcal C|.
\end{equation*}
 Since
$
|\m C|=  |\G|\le\binom{n-s-3}{k-2}
       =\binom{|Y|-2}{|Y|-k},
$
$\mathcal C \subset {[|Y|-2]\choose |Y|-k}$.
Then by Theorem \ref{shadow-theorem}, we obtain
\[
\frac{|\partial_{k-1} \m C|}{{|Y|-2\choose k-1}}\ge \frac{|\m C|}{{|Y|-2\choose |Y|-k}}.
\]
Then
\[
|\mathcal B_Q(Y)| \ge|\partial_{k-1}\mathcal C|\ge \frac{|Y|-k}{k-1}|\m C|=\frac{|Y|-k}{k-1}|\m G|\ge (s+1)|\m G|,
\]
where the last inequality holds by $n\ge(s+2)k$.
\end{proof}

For each $x\in Q$, put
\[
  \mathcal D_x:=
  \left\{R\in\binom{Y}{k-1}:\{x\}\cup R\notin\F\right\},
  \qquad d:=\sum_{x\in Q}|\m D_x|.
\]
We show that
\begin{equation}\label{joint-missing}
 (s+2)d\ge(s+1)|\mathcal B_Q(Y)|.
\end{equation}
\begin{proof}[Proof of (\ref{joint-missing})]
Choose $s+2$ pairwise disjoint $(k-1)$-sets $R_0,\ldots,R_{s+1}$
in $Y$. This is possible since $|Y|=n-s-1\ge(s+2)(k-1)$.
Let
\[
\mathcal M:=
\{R_j\cup\{x\}:0\le j\le s+1,\ x\in Q, R_j\cup\{x\}\not\in \m F\}.
\]
\begin{claim}\label{12-8-1}
If $R_i\in\mathcal B_Q(Y)$ for some $i$, then $|\mathcal M|\ge s+1$.
\end{claim}
\begin{proof}
Fix $i$ with $R_i\in\mathcal B_Q(Y)$. In view of (\ref{12-8-2}), there is $G\in\G$
disjoint from $R_i$. Since $G\subset Y$, it is disjoint from
$R_i\cup\{x\}$ for every $x\in Q$.
If all these $s+1$ sets belong to $\mathcal M$, we are done.

Suppose that $A=R_i\cup\{x\}\in\F$. We first show that at least
$s$ members of $\mathcal M$ are disjoint from $A$. 
Note that $G\cap R_i=\emptyset$ and $G\cap Q=\emptyset$. So $G\cap A=\emptyset$.
Since $G\in \F$, $C_A \cap G\ne \emptyset$.  Then $1\le h:=|C_A\cap Y|\le s$. 
At most $s-h$ of the $s$ points in $Q\setminus\{x\}$ belong to
$C_A$, so at least $h$ choices of $y\in Q\setminus\{x\}$ avoid $C_A$.
Also, the $s+1$ sets $R_j$ with $j\ne i$ are pairwise disjoint
subsets of $Y$, so at least $s+1-h$ of them are disjoint from $C_A$.
For each such $R_j$ and $y$, the set $R_j\cup\{y\}$ is disjoint
from both $A$ and $C_A$. It follows that $R_j\cup\{y\}\in\mathcal M$.
So at least
$
h(s+1-h)=s+(h-1)(s-h)\ge s
$
members of $\mathcal M$ are disjoint from $A$. 
Choose $M\in \m M$ satisfying $M\cap Q=\{z\}$ for some $z\in Q$ and $M\cap A =\emptyset$. Thus $x\ne z$.  
If $R_i\cup\{z\}\notin\F$, then 
$|\mathcal M|\ge s+1$. 
If $R_i\cup\{z\}\in\F$, the preceding argument gives at least
$s$ members of $\mathcal M$ disjoint from $R_i\cup\{z\}$. 
In this case $M$ is an additional member, since $z\in M$.
This proves $|\mathcal M|\ge s+1$.
\end{proof}

Consequently, Claim \ref{12-8-1} gives
\begin{equation}\label{12-8-3}
(s+2)|\mathcal M|
\ge (s+1)|\{i:R_i\in\mathcal B_Q(Y)\}|.
\end{equation}
Let $\m R$ be the collection of all ordered choices
$\mathbf R=(R_0,\ldots,R_{s+1})$ of pairwise disjoint
$(k-1)$-subsets of $Y$. For a fixed $R\in\binom{Y}{k-1}$,
let $c$ be the number of choices $\mathbf R\in\m R$ for which
$R_i=R$ for some $i$. 
Note that
\begin{equation}\label{12-8-4}
\text{
$|\mathcal M|=\sum_{x\in Q}|\{i:R_i\in\mathcal D_x\}|$ for each $\mathbf R\in\m R$.}
\end{equation}
Note that every $R\in\binom{Y}{k-1}$ occurs in the same number
$c$ of choices in $\m R$. 
When we sum~(\ref{12-8-3}) over $\m R$,
each pair $(R,x)$ with $x\in Q$ and $R\in\mathcal D_x$ is counted
$c$ times on the left; similarly, each $R\in\mathcal B_Q(Y)$ is counted $c$ times on the
right.
Then by (\ref{12-8-3}) and (\ref{12-8-4}), we obtain 
\[
(s+2)c\,d
=(s+2)\sum_{\mathbf R\in\m R}\sum_{x\in Q}
  \bigl|\{i:R_i\in\mathcal D_x\}\bigr|
\ge (s+1)\sum_{\mathbf R\in\m R}
  \bigl|\{i:R_i\in\mathcal B_Q(Y)\}\bigr|
=(s+1)c\,|\mathcal B_Q(Y)|.
\]
Note that $c\ge 1$ since $|Y|\ge (s+2)(k-1)$.
This proves~\eqref{joint-missing}.
\end{proof}

Using~\eqref{joint-missing} and~\eqref{stability-shadow}, we obtain
\[
  (s+2)d
  \ge (s+1)|\mathcal B_Q(Y)|
  \ge (s+1)^2|\G|
  > s(s+2)|\G|,
\]
where the last follows from $(s+1)^2=s(s+2)+1$.Consequently,
\[
  |\Ds_Q\setminus\F|\ge d\ge\frac{(s+1)^2}{s+2}|\G|>s|\G|=s|\F\setminus\Ds_Q|.
\]
This proves~\eqref{stability1}.
\end{proof}

\section{For small ground sets and shifted families}\label{small-ground}
We first prove Proposition~\ref{steiner}, giving an
upper bound at $n=2k+1$ and a necessary condition
for equality.
We then complete the proof of Theorem~\ref{triples}
by settling the remaining case $n=7$. We finish the section with the proof of
Proposition~\ref{shifted}.

\begin{obser}\label{11-29-1}
Let $n=2k+s$, and $\m F\subset {[n]\choose k}$. Then $\m F\subset {[n]\choose k}$ is s-star-complemented if and only if for every $F\in \m F$, there is $D\in {[n]\choose k}\setminus\F$ such that $F\cap D=\emptyset$.
\end{obser}
Indeed, if $\m F$ is s-star-complemented, then for any $F\in\F$, a cover  $C_F$ of $\Nbh_\F(F)$ of size at most $s$,
as $n=2k+s$, there must be at least one $k$-set $D\subset [n]$ disjoint from $F\cup C_F$, so $D\not\in \m F$; on the other hand, for a family $\m F \subset {[n]\choose k}$, and for any $F\in \m F$, if there is $D\in {[n]\choose k}\setminus\F$ such that $F\cap D=\emptyset$, then every set in $\m N_{\m F}(F)$ must meet the $s$-set $[n]\setminus (F\cup D)$, so  $\m F$ is s-star-complemented.

In the Kneser graph $KG(n,k)$, the vertices are the $k$-subsets
of $[n]$, and two vertices are adjacent if and only if they are
disjoint. A {\it dominating set} in a graph $G$ is a set
$S\subset V(G)$ such that every vertex outside $S$ has a
neighbour in $S$. We write $\gamma(G)$ for the minimum size of a dominating set in $G$.
In a graph, the closed neighborhood of a vertex consists of the vertex itself and all its neighbors.

\begin{proof}[Proof of Proposition~\ref{steiner}]
Each vertex of $\mathrm{KG}(2k+1,k)$ has $k+1$ neighbors,
so its closed neighborhood has $k+2$ vertices.
By Observation~\ref{11-29-1},
$\m D=\binom{[2k+1]}k\setminus\F$ is a dominating
set in $KG(2k+1,k)$. Thus
\[
 (k+2)|\m D|\ge\binom{2k+1}{k}, \quad |\m F|\le \frac{k+1}{k+2} \binom{2k+1}{k}.
\]
Suppose that equality holds.
Then these closed neighborhoods partition the vertex set $\binom{[2k+1]}{k}$.
If two distinct members $D,D'\in\mathcal D$ satisfied
$|D\cap D'|=k-1$, then the $k$-set
$[2k+1]\setminus(D\cup D')$ would belong to both of their
closed neighborhoods, contradicting the partition.
Thus each $(k-1)$-set lies in at most one member of $\m D$.
Since
$
 k|\m D|=\binom{2k+1}{k-1},
$
each lies in exactly one member.
Hence $\m D$ is a Steiner system $S(k-1,k,2k+1)$.

Conversely, let $\m D$ be a Steiner system $S(k-1,k,2k+1)$ on $[2k+1]$.
By Hammond and Smith~\cite{HammondSmith1975}, the closed neighborhoods of its blocks
partition the vertex set of $KG(2k+1,k)$. Thus every $k$-set outside $\m D$ is
disjoint from a block, so $\binom{[2k+1]}k\setminus\m D$ is star-complemented by
Observation~\ref{11-29-1}. Since each closed neighborhood has $k+2$ vertices,
$(k+2)|\m D|=\binom{2k+1}{k}$.
\end{proof}

\begin{proof}[Proof of Theorem~\ref{triples}]
For $n\ge8$, apply Theorem \ref{double}, we are done.
It remains to consider $n=7$.
By Proposition~\ref{steiner},
$
 |\F|\le\frac45\binom73=28,
$
with equality only if
$\binom{[7]}3\setminus\F$ is a Steiner system $S(2,3,7)$,
that is, a Fano plane.
\end{proof}

Finally, we prove Proposition~\ref{shifted} using shiftedness
and the Erd\H{o}s--Ko--Rado theorem.
\begin{proof}[Proof of Proposition~\ref{shifted}]
Put
$$\m F_1:=\{F\in \m F: F\cap [s]=\emptyset\}, \quad \m F_2:=\{F\in \m F: F\cap [s]\ne \emptyset\}.$$

We show that $\m F_1$ is intersecting. Indeed, if not, then there are $A,B\in\F_1$ such that $A\cap B=\emptyset$.
Since $\m F$ is shifted,
${A\cup [s]\choose k}\subset \Nbh_\F(B)$. Note that $\tau({A\cup [s]\choose k})=s+1$. Hence, $\tau(\Nbh_\F(B))\ge s+1$, contradicts to the s-star-complemented property.
Since $n-s \ge 2k$, the Erd\H{o}s--Ko--Rado theorem
\cite{EKR} gives
$
 |\m F_1|\le\binom{n-s-1}{k-1}.
$
Together with $|\m F_2|\le {n\choose k}-{n-s\choose k}$, we get (\ref{shifted-bound}).

Suppose (\ref{shifted-bound}) holds with equality. Then $|\m F_1|={n-s-1\choose k-1}$ and $|\m F_2|= {n\choose k}-{n-s\choose k}$.
This implies that every $k$-set $F$ with
$F\cap [s]\ne \emptyset$ belongs to $\F$.
If some $A\in\F$ that satisfies $A\cap [s+1]=\emptyset$, then $ \binom{A\cup[2,s+1]}k\subset \m F$ by  shiftedness, and $n\ge2k+s$ allows us to choose a $k$-set $B$ with
$B\cap(A\cup[s+1])=\{1\}$. Thus $B\in\F$, and
$
  \binom{A\cup[2,s+1]}k \subset\Nbh_\F(B).
$
However, $\tau( \binom{A\cup[2,s+1]}k)=s+1$, and hence $\tau(\Nbh_\F(B))\ge s+1$, a contradiction.
Thus $\F\subset\Ds_{[s+1]}$, and equality forces
$\F=\Ds_{[s+1]}$.
\end{proof}

\section{Further questions}\label{further-questions}

For $k\ge3$ and $s\ge1$, Theorem~\ref{general} gives
uniqueness up to isomorphism whenever $n\ge(s+2)k$. How far can
this range be extended? Let $n_0(k,s)$ be the smallest $N$ such that Theorem~\ref{general} holds for every $n\ge N$. Theorem~\ref{triples} gives $n_0(3,1)=8$. For all $k\ge3$ and
$s\ge1$, Theorem~\ref{general} and Construction~\ref{fano} below give
\[
 2k+s+1\le n_0(k,s)\le(s+2)k.
\]

\begin{constructure}\label{fano}
Let $k\ge3$, $s\ge1$, and $n=2k+s$. Put $W=[n]\setminus[s+6]$,
and let $\m L$ be the lines of a Fano plane on $[7]$.
Start with $\binom{W\cup[5]}{k}$. For each $R\in\binom{W}{k-3}$,
replace the ten sets $R\cup B$, $B\in\binom{[5]}3$, by the seven
sets $R\cup L$, $L\in\m L$. Denote the resulting family by $\m D$
and put $\F=\binom{[n]}k\setminus\m D$.
\end{constructure}
Applying Observation~\ref{11-29-1}, it's not difficult to check that the family $\m F$ defined as above is s-star-complemented, and 
$
 |\F|>T_{s+1}(n,k).
$
The following construction shows that the maximum density of a
star-complemented family tends to $1$ when $k\to\infty$ and
$n/k\to2$, with $n\ge2k+1$. 

\begin{constructure}\label{12-8-5}
Fix an integer $t\ge2$ and put $m=\lfloor 2^t/\sqrt t\rfloor$.
For all sufficiently large $k$, choose pairwise disjoint $t$-sets
$P_1,\ldots,P_m$ in $[n]$. Take all $k$-sets $E$ meeting every
$P_i$ and satisfying $|P_j\setminus E|\le1$ for some $j$.
\end{constructure}
Every member disjoint from $E$ must meet $P_j\setminus E$, so this family is star-complemented. 
By taking $t$ large and then $k$ large, we obtain a family of
density arbitrarily close to $1$.

For $s=1$, Theorem~\ref{double} and the Construction \ref{12-8-5} give
\[
 2<\liminf_{k\to\infty}\frac{n_0(k,1)}k
 \le\limsup_{k\to\infty}\frac{n_0(k,1)}k\le1+\sqrt2 .
\]
Indeed, at $n=n_0(k,1)$, the union of two full stars is extremal. 
If $n_0(k,1)/k$ tended to $2$ along a subsequence, then at
$n=n_0(k,1)$ the maximum density would tend to $3/4$, a contradiction.

\begin{question}
Does $n_0(k,1)/k$ converge as $k\to\infty$? If so, what is its limit?
\end{question}

Suppose $s=1$ and $n=2k+1$. By Observation~\ref{11-29-1},
a family $\F\subset\binom{[2k+1]}k$ is star-complemented if and
only if each member of $\F$ is disjoint from some missing $k$-set.
Equivalently, the missing $k$-sets form a dominating set in
$\mathrm{KG}(2k+1,k)$. Thus the minimum number of $k$-sets one
must delete to obtain a star-complemented family is
$\gamma(\mathrm{KG}(2k+1,k))$.
Proposition~\ref{steiner} gives the lower bound below, with
equality precisely when a Steiner system $S(k-1,k,2k+1)$ exists.
For the upper bound, observe that a family of $k$-sets with a
member in every $(k+1)$-set dominates $\mathrm{KG}(2k+1,k)$,
since the complement of each $k$-set has size $k+1$. Applying
the Tur\'an bound of Gao, Kuang, Pikhurko and
Wang~\cite{GKPW2026}, we obtain
\[
 \frac{1}{k+2}\binom{2k+1}{k}
 \le \gamma(\mathrm{KG}(2k+1,k))
 \le \frac{4}{k+2}\binom{2k+1}{k}.
\]

\begin{question}
Is the minimum number of missing $k$-sets asymptotic to
$\binom{2k+1}{k}/(k+2)$ as $k\to\infty$, even for values of $k$
for which no Steiner system $S(k-1,k,2k+1)$ exists?
\end{question}

Pikhurko~\cite{Pikhurko2025} asked whether one can
choose a family of $k$-sets of density at most $(1+o(1))/k$ with
a member in every $(k+1)$-set, uniformly in the size of the ground
set. Such a bound on $2k+1$ points alone would give an affirmative
answer to the question above.

\paragraph*{AI disclosure}
The author used AI tools to perform some calculations, improve the language, assist in error correction and simplifying the arguments in this paper. 
In particular, in preparing the `Further questions' section, the author used
AI to test $n_0(k,s)\le 2k+2s$
for all $k\ge3$ and $s\ge1$. It provides a counterexample Construction \ref{12-8-5}. The author has independently verified the final content and takes full responsibility for it.

\end{document}